\documentclass[11pt,a4paper]{article}
\usepackage[a4paper,left=24mm,right=24mm,top=24mm,bottom=25mm,headheight=14pt]{geometry}
\usepackage{amsmath,amssymb,amsthm,mathtools}
\usepackage{booktabs,xcolor,pict2e,fancyhdr}
\usepackage[unicode,colorlinks=true]{hyperref}
\usepackage{caption}
\definecolor{blue}{HTML}{153D54}
\definecolor{sea}{HTML}{006862}
\definecolor{warm}{HTML}{AD4921}
\definecolor{linecol}{HTML}{CDD9DD}
\hypersetup{linkcolor=sea,citecolor=sea,urlcolor=sea,pdftitle={How Complex Must a Polynomial Controller Be? A Sharp Doubly Logarithmic Degree Threshold for a Growing Arithmetic System},pdfauthor={Latchezar Tomov}}
\newcommand{\R}{\mathbb R}

\newcommand{\PP}{\mathbb P}
\newcommand{\one}{\mathbf 1}
\newcommand{\dd}{\,\mathrm d}
\newcommand{\dist}{\operatorname{dist}}

\newcommand{\avg}[1]{\langle #1\rangle}

\newtheorem{theorem}{Theorem}
\newtheorem{corollary}[theorem]{Corollary}
\newtheorem{proposition}[theorem]{Proposition}
\newtheorem{lemma}[theorem]{Lemma}

\allowdisplaybreaks[2]
\newcount\PrintedSheets
\AddToHook{shipout/after}{\global\advance\PrintedSheets by 1}
\AddToHook{enddocument/afterlastpage}{%
  \typeout{PrimeGain - printed pages = \the\PrintedSheets}%
}
\begin{document}
\typeout{PrimeGain - start - \jobname.tex}

\thispagestyle{plain}
\begin{center}
{\Large\bfseries\color{blue}
How Complex Must a Polynomial Controller Be?\par}
\vspace{4pt}
{\large\bfseries\color{blue}
A Sharp Doubly Logarithmic Degree Threshold\\[1pt]
for a Growing Arithmetic System\par}
\vspace{6pt}
{\large Latchezar Tomov}\\[3pt]
{\small Department of Informatics, New Bulgarian University, Sofia, Bulgaria\\
\href{mailto:lptomov@nbu.bg}{lptomov@nbu.bg} \quad
\href{https://orcid.org/0000-0003-1902-6473}{ORCID 0000-0003-1902-6473}}\\[5pt]
{\small 13 December 2026 \quad $\cdot$ \quad
\href{https://luchesart.github.io/How-Complex-Must-a-Polynomial-Controller-Be/}{Interactive proof map}
\quad $\cdot$ \quad
\href{https://github.com/luchesart/How-Complex-Must-a-Polynomial-Controller-Be/}{Lean proofs on GitHub}}
\end{center}
\begin{abstract}
An arithmetic system of even integers coupled through shared primes can grow without
bound. Yet the number of coefficients a single polynomial controller needs to achieve excess
energy $O(1/X)$ grows only doubly logarithmically in the block length $X$. Each observation
counts the representations of an even integer as a sum of two primes. A separate gain for
each represented integer cancels its residual exactly. Here one polynomial in the position of
the integer sets all the gains. This research is part of my program to reintepret problems from
various fields of mathematics as control-theoretic problems. In this case we are using number
theory to understand control theory and vice versa. I tried to see what would happen if there
are "misses" among the even numbers - even numbers without a representation as a sum of
two primes numbers.

In a block of $X$ consecutive even integers, each integer with no such representation contributes
one unit of energy whatever the gain. Let $\Delta_d$ be the least energy above this fixed
contribution for a polynomial of degree at most $d$. With $L=\log X$ and $\rho=3+2\sqrt2$, we prove
that, as $d\to\infty$ with $d^5=O(L)$,
\[
  9X\Delta_d\ \sim\ \pi L^2\rho^{-2d-2}+16d^{-10}.
\]
The shared primes give a simple leading gain profile, $8-2t-2/t$. Its pole accounts for
the first term. Logarithmic singularities in the first correction account for the second. The
degree threshold for excess $O(1/X)$ is $\log_\rho\log X+O(1)$. For the finer tolerance $O(1/(X L^A))$,
$0<A\le2$, it grows on the scale $L^{A/10}$. These bounds count the coefficients needed to specify
the gains. Whether all sufficiently large even integers have a representation remains open
here.

We also hold the controlled rows and the error criterion fixed and change which rows
are compared. Counting shared primes over all preceding rows gives the linear profile
$2t$. For the same excess $O(1/X)$, degree one is then necessary and sufficient.
For sufficiently large blocks, the block count gives the smaller minimum excess
with constant gains. At every fixed positive polynomial degree the ordering
eventually reverses. A fixed rational law also achieves $O(1/X)$ for the block.
\end{abstract}

\section{One gain law for many observations}
\label{sec:opening}
The starting point of this work is a general question in control theory. How complicated must a
controller be in order to control a system of increasing complexity? Must the complexity of the
controller grow at a rate comparable to that of the system, or can a relatively simple control law
remain effective as the system grows without bound?

We investigate this question in an arithmetic setting. Consider the representations of a collection
of even integers as sums of two primes. These representations are interconnected because the
same prime can participate in the representations of many different integers. As the collection
grows, both the number of representations and the number of relations between them increase.
The distribution of the primes makes the resulting structure highly irregular.

To study this structure from the viewpoint of control theory, we associate a discrete-time
feedback system with it. The arithmetic relations determine the parameters of the system. The
controller determines how strongly each representation contributes to the correction of the corresponding
observation. The prime numbers themselves remain unchanged. What we control is
the behaviour of a dynamical system constructed from their arithmetic relations.

If we were free to choose a separate gain for every represented integer, we could compensate
its contribution exactly. The price of this freedom is that the description of the controller may
become as large as the collection of observations itself. We therefore impose a common control
law. The gain assigned to each integer is obtained by evaluating a single polynomial at its relative
position within the collection. The coefficients of this polynomial are the adjustable parameters
of the controller. Its degree thus provides a natural measure of controller complexity.

The quality of the control law is measured by the discrepancies that remain after compensation.
We normalize these discrepancies and sum their squares. We call the resulting quantity the
\emph{energy} of the system. The feedback construction gives
this quantity a direct dynamical meaning.
It is the factor by which the output of the closed-loop system is multiplied at each successive time
step. An energy below one guarantees asymptotic stability. Within this range, a smaller energy
gives faster convergence to equilibrium.

There is, however, an essential arithmetic limitation. If an even integer has no representation
as a sum of two primes, there is no representation through which the controller can act. Such
an integer contributes one irreducible unit of energy, independently of the complexity of the
controller. This separates the part of the problem that can be resolved by control from the part
that depends on the existence of prime representations.

The central result of this paper is that the complexity of the arithmetic system and the complexity
of its controller can grow at radically different rates. Although the number of arithmetic
relations can increase without bound, the number of polynomial coefficients required to reduce
the controllable part of the energy to the order of the reciprocal of the block length grows only
doubly logarithmically in that length.

The explanation lies in the emergence of a simple global structure from highly irregular local
arithmetic data. Individual prime representations fluctuate considerably, yet their aggregate
behaviour gives rise to a regular profile that can be approximated efficiently by polynomials.
The controller exploits this regularity, and the accuracy with which it can do so determines the
optimal degree of the polynomial.

There is a second question. How much of the required complexity comes from the
primes themselves, and how much comes from the way we compare the observations?
Consider a prime in a given representation. We can count its other uses within
a fixed block, or we can count all its earlier uses. We shall prove that the second
choice allows a single straight line to meet the same accuracy requirement for
arbitrarily large blocks. The difference comes from what happens to the possible
partners of a prime at the ends of the block.

The table below gives the two answers. Here $t$ runs from $1$ to $2$ as we move
across the block. The middle column gives the main part of the ideal gain after
division by the common scale $X/\log X$. Both columns of results refer to the
same accuracy and the same set of integers to be controlled.
\begin{center}
\small
\begin{tabular}{@{}lcc@{}}
\toprule
Rows used for comparison & Leading gain profile & Degree for excess $O(1/X)$\\
\midrule
All earlier rows & $2t$ & $1$\\[2pt]
Other retained rows in the block & $8-2t-2/t$ &
$\displaystyle\frac{\log\log X}{\log(3+2\sqrt2)}+O(1)$\\
\bottomrule
\end{tabular}
\end{center}

Figure~\ref{control-diagram} separates the construction into two steps. For a fixed block of $X$ consecutive even
integers, the upper branch computes one error for each row $i$. Once we have chosen the polynomial,
the resulting vector $z$ stays fixed. The lower loop uses $z$ at every time step $n$. Thus $i$ tells us
which integer we are considering, while $n$ tells us how many times the signal has travelled around
the loop.

\begin{center}
\begin{minipage}{\linewidth}
\centering
\setlength{\unitlength}{1pt}
\begin{picture}(442,155)
\small\color{blue}\linethickness{0.65pt}
\put(0,147){\makebox(0,0)[l]{\sffamily\bfseries Row gains}}
\put(0,111){\makebox(0,0)[l]{$t_i=i/X$}}
\put(39,111){\vector(1,0){19}}
\put(58,96){\framebox(103,30){}}
\put(109.5,118){\makebox(0,0){\sffamily Polynomial gain}}
\put(109.5,105){\makebox(0,0){$k_i=(X/L)p(t_i)$}}
\put(161,111){\vector(1,0){18}}
\put(179,99){\framebox(40,24){$\times a_i$}}
\put(219,111){\vector(1,0){31}}
\put(242,119){\makebox(0,0){$-$}}
\put(260,111){\circle{20}}
\put(260,111){\makebox(0,0){$\Sigma$}}
\put(260,149){\makebox(0,0){$1+B_i$}}
\put(260,140){\vector(0,-1){19}}
\put(269,129){\makebox(0,0){$+$}}
\put(270,111){\vector(1,0){36}}
\put(288,119){\makebox(0,0){$v_i$}}
\put(306,96){\framebox(92,30){}}
\put(352,118){\makebox(0,0){\sffamily Normalize}}
\put(352,105){\makebox(0,0){$\times\,1/(1+Pa_i)$}}
\put(398,111){\vector(1,0){27}}
\put(432,111){\makebox(0,0){$z_i$}}
{\color{sea}\linethickness{0.55pt}
\multiput(432,84)(0,5){4}{\line(0,1){2.5}}
\multiput(122,81)(5,0){63}{\line(1,0){2.5}}
\put(122,81){\vector(0,-1){23}}
\put(313,81){\vector(0,-1){23}}
\put(217.5,90){\makebox(0,0){$z=(z_i)_{i\in J}$}}}
\put(0,70){\makebox(0,0)[l]{\sffamily\bfseries State feedback}}
\put(43,43){\circle*{2.8}}
\put(43,43){\vector(1,0){39}}
\put(60,51){\makebox(0,0){$x_n$}}
\put(82,28){\framebox(80,30){}}
\put(122,50){\makebox(0,0){\sffamily Readout}}
\put(122,37){\makebox(0,0){$z^{\mathsf T}$}}
\put(162,43){\vector(1,0){109}}
\put(216,52){\makebox(0,0){$s_n=z^{\mathsf T}x_n$}}
\put(271,28){\framebox(84,30){}}
\put(313,50){\makebox(0,0){\sffamily State update}}
\put(313,37){\makebox(0,0){$s_n\mapsto z\,s_n$}}
\put(355,43){\vector(1,0){76}}
\put(400,51){\makebox(0,0){$x_{n+1}$}}
\put(389,43){\circle*{2.8}}
\put(389,43){\line(0,-1){37}}
\put(389,6){\vector(-1,0){129}}
\put(173,0){\framebox(87,13){\footnotesize\sffamily One-step delay}}
\put(173,6){\line(-1,0){130}}
\put(43,6){\vector(0,1){37}}
\end{picture}
\captionsetup{hypcap=false}

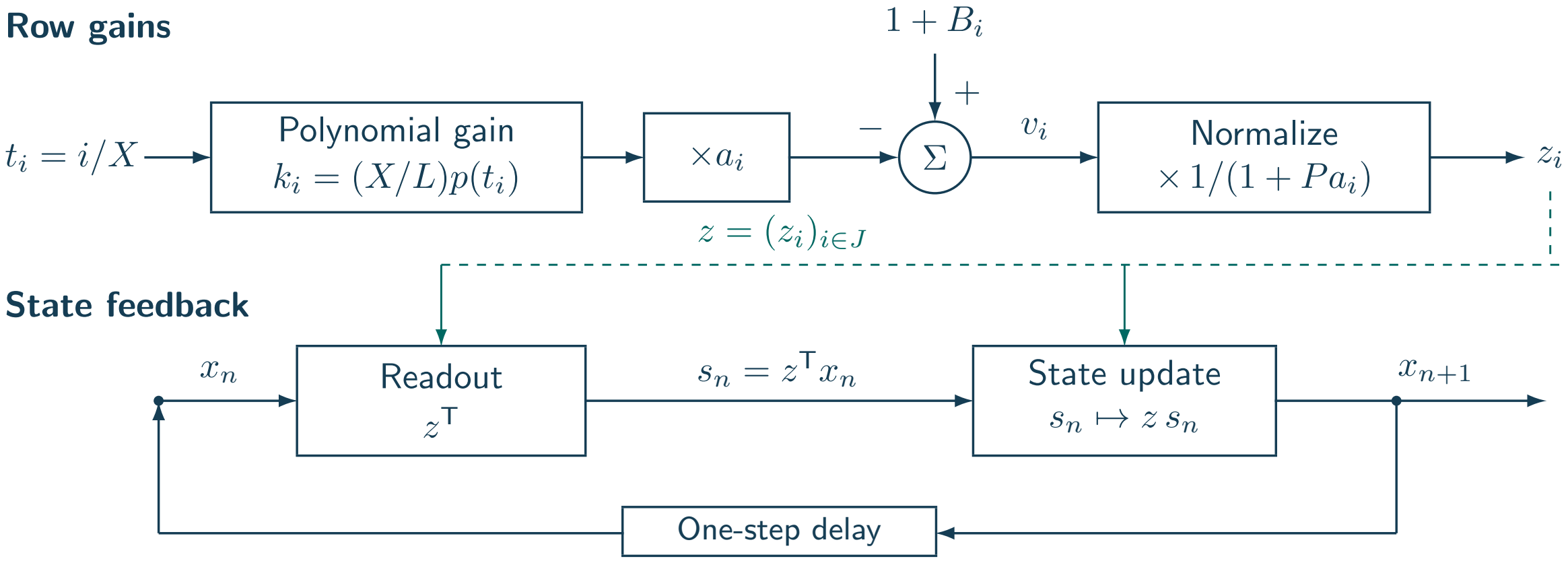
\captionof{figure}{Polynomial gain and discrete-time feedback. In row $i$, $a_i$ counts prime
pairs and $B_i$ sums the
endpoint overlap with each other row. Here $P$ is the total pair count and $L=\log X$. The dashed lines
supply the same vector $z$ to both state blocks. Since $s_{n+1}=E_X(k)s_n$ with $E_X(k)=z^{\mathsf T}z$, the
origin is asymptotically stable exactly when $E_X(k)<1$.}
\label{control-diagram}
\end{minipage}
\end{center}

\subsection*{An illustrative example}

Let us follow a single error through both parts of Figure~\ref{control-diagram}. We first choose the gains, then
ask how much of a signal returns after one trip around the loop.

For $X=5$ the block consists of $10,12,14,16,18$. We can set aside $10=5+5$ and $14=7+7$
immediately. For each of the remaining integers $2i$, Table~\ref{opening} lists the pairs of primes that add up
to it. Each pair is counted once, regardless of order.

\begin{center}
\begin{minipage}{\linewidth}
\centering
\captionsetup{hypcap=false}
\captionof{table}{The three rows for $X=5$. The ideal gain is the amount
to subtract per pair to bring the row
total to zero.}\label{opening}
\small
\begin{tabular}{@{}cclcccc@{}}\toprule
Row $i$ & Target $2i$ & Prime pairs & Count $a_i$ & Overlap $B_i$ & $1+B_i$ & Ideal gain\\\midrule
6 & 12 & $5+7$ & 1 & 3 & 4 & $4$\\
8 & 16 & $3+13,\quad 5+11$ & 2 & 4 & 5 & $5/2$\\
9 & 18 & $5+13,\quad 7+11$ & 2 & 5 & 6 & $3$\\\bottomrule
\end{tabular}
\end{minipage}
\end{center}

\noindent\textbf{What is a gain?}
In our model each row starts with one unit. We add one for every prime it
shares with another row, counting each other row separately. The row for $16$ shares $5$ with $12$ and $5,11,13$
with $18$. Its overlap is therefore $B_8=1+3=4$, and its starting value is five. The gain $k_8$
tells us how much to subtract for each of the two pairs. To leave zero we need $5-2k_8=0$, so $k_8=5/2$.
The same calculation gives $4$ and $3$ for the other two rows.

\medskip
\noindent\textbf{What does the polynomial do?}
We could store the three gains separately. Let us try to
manage with just two numbers, $6$ and $-1/3$, the intercept and slope of a straight line. Substituting
the row index $i$ gives
\[
 k_i=6-\frac{i}{3}
 \qquad\Longrightarrow\qquad
 k_6=4,\quad k_8=\frac{10}{3},\quad k_9=3.
\]
The line fits the two outer rows exactly. For $16$ it subtracts too much, leaving $v_8=5-2(10/3)=-5/3$.
The diagram uses the scaled position $t_i=i/X$ and writes $k_i=(X/L)p(t_i)$. For $X=5$ the
same line is therefore given by $p(t)=(L/5)(6-5t/3)$.

\medskip
\noindent\textbf{How large is the error?}
A mistake of one unit in the gain changes the row total by one unit
for $12$ but by two units for $16$. To make the rows comparable, the last block in the upper branch
divides each residual by $1+Pa_i$. There are $P=5$ pairs in the table and $a_8=2$ in the middle
row. Hence $z_8=(-5/3)/(1+5\cdot2)=-5/33$. The upper branch has now supplied the lower loop
with the vector $z=(0,-5/33,0)^{\mathsf T}$.

\medskip
\noindent\textbf{Why do the errors enter as squares?}
Suppose the readout in the lower loop is $s_n=1$. The
state update multiplies this signal by each entry of $z$, giving $x_{n+1}=z$. After the one-step delay,
the readout multiplies each component by the same entry again and adds the results. Thus
\[
 s_{n+1}=0^2+(-5/33)^2+0^2=\frac{25}{1089}.
\]
Only about $2.3\%$ of the signal returns. For any signal $s_n$, the
amount sent to component $i$ is $z_i s_n$
and the amount it returns is $z_i^2 s_n$. The sum of the squared errors, which we call the
\emph{energy} $E_X(k)=\sum_i z_i^2$, is therefore the factor by which the loop
multiplies the signal at each step.

\medskip
\noindent\textbf{What do we gain from one more coefficient?}
Keep the two outer values fixed and add a
term that vanishes at both. The resulting quadratic
\[
 k_i=6-\frac{i}{3}+\frac{5}{12}(i-6)(i-9)
\]
subtracts $5/6$ from the middle gain, bringing it from $10/3$ to $5/2$. All three errors now vanish.
Even the best straight line, which distributes its error over the three rows, leaves a positive energy
of $25/1717$ (Section~\ref{exact}).

With a much larger table, exact interpolation could require nearly as many coefficients as
observations. How few coefficients suffice if we allow a small total error?

\subsection{The block and its cost}

\paragraph{What is a row?}
Take the $X$ even integers $2X,2X+2,\ldots,4X-2$, where $X\ge5$ is an integer.
We label a row by half its target, so the row for $16$ is row $8$ even when we remove some of the
rows above it. This convention has a useful consequence. The two summands in a pair with sum $2i$
have midpoint $i$. They can coincide only in the pair $i+i$, and this pair settles the question
of representation whenever $i$ is prime. We set aside that entire row, including any other pairs it
may contain. Thus the original and the retained sets of row labels are, respectively,
\[
 I=\{X,X+1,\ldots,2X-1\},\qquad J=I\setminus\PP ,
\]
where $\PP$ denotes the primes.

For $i\in J$, let $a_i$ be the number of unordered prime pairs with sum $2i$. Sometimes we want
to know \emph{which primes} occur, irrespective of how we listed the pairs. We call the two summands
the \emph{endpoints} of a pair and write $P_i$ for the set of all these primes in row $i$. For instance,
\[
 16=3+13=5+11,\qquad a_8=2,\qquad P_8=\{3,5,11,13\}.
\]
If we know that $5$ occurs in this row, its partner must be $16-5=11$. The same reasoning
applies to every summand. Different pairs in a row therefore have no summand in common. Each
contributes two distinct primes, so $|P_i|=2a_i$.

\paragraph{Two ways in which the same prime matters.}
Think first of sieving. When we reach $5$, crossing out its multiples removes $25$
from consideration, but $30$ was already crossed out by both $2$ and $3$.
To find how many candidates survive, we need to know where the exclusions overlap.
Now take the primes that survive and form sums. The same $5$ occurs in
$12=5+7$, $16=5+11$ and $18=5+13$. Here an overlap means that two sums use
the same prime. This is the dependence we count in the controller. The sieve
explains why one might ask about overlaps in the first place. Its successive
stages do not add feedback loops to Figure~\ref{control-diagram}.

\paragraph{What is a connection between rows?}
Viewed from
the row for $16$, the prime $5$ gives one connection to $12$ and one to $18$. We count both. The intersection $P_i\cap P_j$
lists exactly the primes responsible for connections between $i$ and $j$. Write $P$ for the total
number of pairs in the retained rows, $B_i$ for the number of connections from row $i$, $S$ for the rows
containing a pair, and $h$ for the number of empty rows. In symbols,
\begin{equation}\label{rows}
 P=\sum_{i\in J}a_i,\quad B_i=\sum_{j\in J\setminus\{i\}}|P_i\cap P_j|,
 \quad S=\{i\in J:a_i>0\},\quad h=|J\setminus S|.
\end{equation}

\paragraph{Why does the product $P a_i$ appear?}
Choose one of the $a_i$ pairs in our row and compare it
with each of the $P$ pairs in the block. The two choices give $a_iP$ comparisons. For row $8$ there are
two choices on the left and five across the top. Enter a one when the two pairs belong to different
rows and share a prime. The dashes mark comparisons within row $8$, which contribute zero.
\begin{center}
\begin{tabular}{@{}lccccc@{}}
\toprule
 & \multicolumn{1}{c}{$12$} & \multicolumn{2}{c}{$16$} & \multicolumn{2}{c}{$18$}\\
\cmidrule(lr){2-2}\cmidrule(lr){3-4}\cmidrule(lr){5-6}
Pair for $16$ & $5+7$ & $3+13$ & $5+11$ & $5+13$ & $7+11$\\
\midrule
$3+13$ & $0$ & --- & --- & $\mathbf{1}$ & $0$\\
$5+11$ & $\mathbf{1}$ & --- & --- & $\mathbf{1}$ & $\mathbf{1}$\\
\bottomrule
\end{tabular}
\end{center}
The ten positions give $P a_8=10$, whereas the four ones give $B_8=4$. This count works in
general. Two pairs from different rows cannot share both summands, since they have different
sums. Conversely, each prime shared by two rows identifies exactly one pair in each. Thus $B_i$
counts the matches among the $P a_i$ positions.

\paragraph{From a count to a controlled error.}
We choose to give each row one initial unit, so that a
row with no pairs will leave a visible error. Including this unit in both the observed count and
its scale gives the fraction $(1+B_i)/(1+P a_i)$ before control. Since $B_i\le P a_i$, this fraction lies
between zero and one, and even an empty row has a well-defined value. The gain $k_i$ specifies how
much to subtract per pair, so the total correction is $k_i a_i$. The unscaled error $v_i$, its value $z_i$ after
division by the row scale $D_i=1+P a_i$, and the total squared cost are therefore
\begin{equation}\label{energy}
 v_i(k)=1+B_i-k_i a_i,\qquad z_i(k)=\frac{v_i(k)}{D_i},\qquad
 E_X(k)=\sum_{i\in J}z_i(k)^2 .
\end{equation}
For $16$ this gives $z_8=(5-2k_8)/11$. There is a second reason for choosing this scale. On every
represented row we can divide numerator and denominator by $a_i$ to obtain
\[
 k_i^\circ=\frac{1+B_i}{a_i},\qquad
 z_i=\frac{k_i^\circ-k_i}{P+1/a_i}\quad(i\in S).
\]
Here $k_i^\circ$ is the gain that would cancel the row exactly. A unit error in the gain now costs between
$1/(P+1)$ and $1/P$ in absolute normalized error, however many pairs the row contains. For large $P$
the controller is consequently fitting the ideal gains with almost equal weights.

\paragraph{How the error becomes a feedback multiplier.}
Fix the gains and collect the errors in a
column $z$. In the lower loop of Figure~\ref{control-diagram}, a state $x_n$ has one component per retained row.
The readout adds these components with weights $z_i$, and the return path distributes the resulting
scalar using the same weights. Writing out one complete step gives
\[
 s_n=z^{\mathsf T}x_n,\qquad x_{n+1}=z s_n=zz^{\mathsf T}x_n,\qquad
 s_{n+1}=z^{\mathsf T}x_{n+1}=(z^{\mathsf T}z)s_n=E_X(k)s_n .
\]
Each error occurs twice in one trip around the loop. This accounts for the squares in \eqref{energy} and
explains the name \emph{energy} for this dimensionless cost. After the first update the state is a multiple
of $z$. Thus decay to zero from every initial state amounts to $E_X(k)<1$. Proposition~\ref{stable} gives the
equivalent matrix test, with $D=\operatorname{diag}(D_i)$ the diagonal matrix of row scales.

\paragraph{Which part of the cost can we reduce?}
If $a_i=0$, the row has no summands to share and
no pairs on which the gain can act. In \eqref{energy} this gives $z_i=1$ for every $k_i$. The formula for
$k_i^\circ$ would involve division by zero here. Keeping these rows separate gives the exact identity
\[
 E_X(k)=h+\sum_{i\in S}\frac{(k_i^\circ-k_i)^2}{(P+1/a_i)^2}.
\]
The first term counts the targets with no representation. The second measures the cost of using
a common rule in place of a table of ideal gains. How small can we make the second term? Can
we prove that the first vanishes? We answer the first question.

\subsection{What the degree measures}

To apply the same rule to blocks of different lengths we measure position by $t_i=i/X$. Each block
now starts at $1$ and ends one mesh step $1/X$ short of $2$. Put $L=\log X$, with natural logarithms
throughout. We write the gain law as
\[
 k_i=\frac XL p(t_i),\qquad
 p(t)=c_0+c_1t+\cdots+c_dt^d .
\]
The $d+1$ real numbers $c_0,\ldots,c_d$ are shared by all the rows. Why take out $X/L$? A given prime
has an interval of possible partners of length at most $2X$. Near $X$ the fraction of integers that are
prime is roughly $1/\log X$. An interval of length comparable to $X$ therefore suggests a count of
order $X/L$. The ideal gain counts connections per pair on this scale. For fixed $X$ we can absorb
the factor into the coefficients.

Write $\Pi_d$ for all real polynomials of degree at most $d$, including zero. In an expression such
as $E_X((X/L)p)$ the function is evaluated at every $t_i$. The smallest excess achievable with this
many coefficients is
\begin{equation}\label{delta}
 \Delta_d(X)=\min_{p\in\Pi_d}\left\{E_X\big((X/L)p\big)-h\right\}.
\end{equation}
The coefficients may be chosen after examining the entire block. We count the numbers needed to
specify the controller separately from the work of finding the prime pairs, fitting the polynomial
and storing each number to a given precision.

\paragraph{Why ask for an excess of order $1/X$?}
A block contains $X$ targets. If the normalized error on
each represented row were at most $1/X$, the sum of its squares would be at most $X(1/X)^2=1/X$.
We ask for this accuracy in the aggregate, allowing some rows to be harder to fit than others.
Equivalently, we ask that $X\Delta_d$ stay bounded as the block grows. Even the zero gain gives a
vanishing excess, but it misses this target by a factor of order $(\log X)^2$, as Corollary~\ref{rules} shows.

For $X=262\,144$, the $241\,754$ tested rows contain $1\,244\,504\,396$ prime pairs. In Table~\ref{numbers} the
scaled excess is about $202.91$ with zero gain, $1.211442$ with the best constant and $0.001444$ with
a quadratic. Three fitted numbers thus improve on zero gain by a factor of about $140\,000$. What
regularity can a quadratic be finding in the prime pairs?

\paragraph{The curve behind the table.}
Fix a prime summand. Its possible partners must bring the sum
into $[2X,4X)$. A small summand leaves an interval of length $2X$ available. Once the summand
exceeds $2X$, the requirement that its partner be positive shortens this interval. Averaging the
available lengths over both summands of a pair leads, after scaling, to the curve
\[
 g(t)=8-2t-2/t,\qquad 1\le t\le2 .
\]
Section~\ref{sec:profile} derives this formula and estimates the error in replacing the actual scaled gains
$(L/X)k_i^\circ$ by a smooth curve. We shall see that the necessary degree depends on how accurately polynomials
can reproduce this curve and its first correction.

There is a useful way to anticipate the answer. In the leading approximation, each
additional degree reduces the error due to $1/t$ by a factor approaching
$1/(3+2\sqrt2)$. The accuracy we need in these scaled units is of order $1/\log X$.
How many times must we apply a fixed reduction factor to reach that accuracy?
Taking a logarithm of $\log X$ gives the doubly logarithmic scale. The lower bound
in Corollary~\ref{degrees} shows why fitting only the observed rows cannot save an
unbounded number of degrees. Section~\ref{sec:past} shows how changing the
comparisons removes the reciprocal term altogether.

\section{Main results}

\paragraph{From a discrete fit to an integral.}
Suppose for a moment that we knew only the curve $g$. If
we fitted a constant to it, we would choose the mean value. For a line we would also adjust the
slope. For a polynomial of degree at most $d$ the corresponding root mean square error is
\[
 \eta_d=\dist_{L^2[1,2]}(g,\Pi_d)
       =\min_{p\in\Pi_d}\left(\int_1^2 |g(t)-p(t)|^2\,dt\right)^{1/2}.
\]
We write $\|f\|_2$ for the square root of the integral of $|f|^2$. The interval has length one, so the
integral already gives the mean.

How does this error enter the energy? Suppose the scaled ideal gains follow $g$ and replace $P+1/a_i$
by $P$ in the row error. Each represented row then contributes approximately $(X/(LP))^2|g(t_i)-p(t_i)|^2$.
There are about $X$ such rows. Replacing their mean by the integral
and using the pair count $P\sim3X^2/L^2$ from Theorem~\ref{analytic} suggests
\[
 X\Delta_d(X)\ \approx\ X^2\left(\frac{X}{LP}\right)^2\eta_d^2
             \ \approx\ \frac{L^2}{9}\eta_d^2 .
\]
This calculation explains both the factor $1/9$ and the scale $1/L$ of the approximation error we
need. Its weak point is that the polynomial can be chosen \emph{after} we see which rows are present.
Lemma~\ref{sample} will justify the replacement of the sample by an integral uniformly over the polynomials
we need.

\paragraph{What limits the accuracy?}
As soon as $d\ge1$, the space $\Pi_d$ contains $8-2t$. The remaining
term $-2/t$ becomes unbounded at zero. Although zero lies outside $[1,2]$, its location determines
how quickly the polynomial error decreases. The change of variable $x=3-2t$ puts the fitting
interval on $[-1,1]$ and sends zero to $3$. The number $\rho=3+\sqrt{3^2-1}=3+2\sqrt2$ comes from
evaluating the Chebyshev polynomials there (Proposition~\ref{cheb}).

In the results below $X$ tends to infinity. We write $u\sim v$ when $u/v\to1$, $u=O(v)$ when $|u|/v$
stays bounded, and $u=o(v)$ when $u/v\to0$, for $v>0$. A subscript on $O$ indicates parameters
on which the bound may depend.

\begin{theorem}[Optimal loss]\label{optimal}
For every fixed integer $d\ge0$,
\begin{equation}\label{fix}
 X\Delta_d(X)\sim \tfrac19 L^2\eta_d^2,\qquad \eta_d>0.
\end{equation}
There are absolute constants $c,C>0$ such that, for all sufficiently large $X$ and every $d\ge1$,
\begin{equation}\label{sandwich}
 (cL\rho^{-d}-C)_+^2\le X\Delta_d(X)\le C^2(1+L\rho^{-d})^2,\qquad u_+=\max(u,0).
\end{equation}
For every integer sequence $d=d(X)\to\infty$ with $d^5=O(L)$,
\begin{equation}\label{law}
 \boxed{\displaystyle
 X\Delta_d(X)\sim\frac{\pi L^2\rho^{-2d-2}+16d^{-10}}{9}.}
\end{equation}
The equivalence is relative to the sum of the two terms.
\end{theorem}

The three estimates answer successively more demanding questions. Equation~\eqref{fix} gives the
price of keeping the degree fixed. The two bounds in \eqref{sandwich} show when $X\Delta_d$ can stay bounded.
Equation~\eqref{law} resolves the smaller errors. Its first term decreases by a factor $\rho^2$ each time we add
one coefficient. Its second term comes from a small correction to $g$ which is harder to approximate.
Once this term dominates, increasing the degree from $d$ to $d+1$ makes a much smaller relative
difference.

\paragraph{How many coefficients suffice?}
The first term stays bounded when $L\rho^{-d}$ does. Solving $\rho^d=L$
gives $d=\log_\rho\log X$. For example, replacing $X$ by $X^2$ adds only $\log_\rho 2<1$ to this
real-valued threshold. The following result allows the integer degree to vary in any way with $X$.
The notation $d\ge\log_\rho L-O(1)$ allows a bounded shortfall below the threshold.

\begin{corollary}[Degree required for a prescribed accuracy]\label{degrees}
For any nonnegative integer schedule $d=d(X)$,
\begin{align}
 \Delta_d(X)=O(X^{-1})\quad &\Longleftrightarrow\quad
 d\ge\log_\rho L-O(1),\label{target}\\
 \Delta_d(X)=o(X^{-1})\quad &\Longleftrightarrow\quad
 d-\log_\rho L\longrightarrow+\infty .\label{small}
\end{align}
For every fixed $0<A\le2$,
\begin{equation}\label{power}
 \Delta_d(X)=O\big(1/(XL^A)\big)\quad\Longleftrightarrow\quad
 d\ge c_A L^{A/10}\ \text{eventually for some }c_A>0.
\end{equation}
If $d\sim b L^{A/10}$ with $b>0$, then $XL^A\Delta_d(X)\to16/(9b^{10})$. More generally, for any positive
$r=r(X)$ with $\log L=o(r)$ and $r^5=O(L)$, we have $X\Delta_d=O(r^{-10})$ exactly when $d\ge c r$
eventually for some $c>0$.
\end{corollary}

To locate the change of regime, equate the orders of the two terms in \eqref{law}. This gives $L\rho^{-d}$ of
order $d^{-5}$. Taking logarithms first gives $d=\log_\rho L+5\log_\rho d+O(1)$ and then
\[
 d=\log_\rho L+5\log_\rho\log_\rho L+O(1).
\]
Beyond this transition the second term sets the accuracy. Asking for $X\Delta_d$ of order $L^{-A}$ then
amounts to making $d^{-10}$ of order $L^{-A}$, which explains the exponent $A/10$.

\subsection{The arithmetic input}

\paragraph{How many other rows use a given prime?}
To understand the correction, return to a single
summand $p$. Each possible partner $q$ determines a row with midpoint $(p+q)/2$. The row is
in our block when $2X-p\le q<4X-p$. First count prime partners in that interval. Then
subtract those for which the midpoint $w$ is itself prime, because those rows were set aside. In the
subtraction both $w$ and $2w-p$ must be prime.

We model the density of primes near $u$ by $\lambda(u)=1/\log u$ for $u\ge3$ and put $\lambda(u)=0$ below $3$.
Only odd primes enter our retained pairs. Conditions on two primes also depend on divisibility.
For an odd prime $\ell$ not dividing $p$, the two requirements $\ell\nmid w$ and $\ell\nmid 2w-p$ exclude two
distinct residue classes. The ratio of the allowed fraction to the fraction for two independent tests is
\[
 \frac{1-2/\ell}{(1-1/\ell)^2}=1-\frac1{(\ell-1)^2}.
\]
Multiplying these typical factors over odd primes gives $C_2=\prod_{\ell>2}(1-(\ell-1)^{-2})$. For odd $p$,
$2w-p$ is automatically odd, which gives a factor of two relative to the independent model. Lemma~\ref{binary}
accounts for the primes dividing the target as well. This reasoning motivates the integrals below.
Their accuracy will follow from counting, without an independence assumption.

\paragraph{Which primes occur in the row we are fitting?}
For a target $2i$ we need both $p$ and its
partner $2i-p$ to be prime. We use their product of densities to weight the possible values of $p$.
Write $M_i(y)$ for the accumulated weight up to $y$. Then $\dd M_i(p)=\lambda(p)\lambda(2i-p)\,dp$. The quantity
$F_X(p)$ estimates how many retained rows contain $p$. We average it using this weight and multiply
by two because each pair has two summands. For real $p$ and $i\in I$ the definitions are
\begin{align}
 F_X(p)&=\int_{2X-p}^{4X-p}\lambda(q)\,dq
       -2C_2\int_X^{2X}\lambda(w)\lambda(2w-p)\,dw,\notag\\
 M_i(y)&=\int_0^y\lambda(p)\lambda(2i-p)\,dp,\qquad
 f_X(i)=\frac{2\int_0^{4X} F_X(p)\,dM_i(p)}{M_i(4X)} .\label{profile}
\end{align}
The upper limit $4X$ covers every possible summand. Dividing by $M_i(4X)$ makes the weights sum
to one. In the actual count of
\emph{other} rows we must also subtract the row itself for each
summand. This changes the average per pair by two, a bounded correction absorbed in \eqref{good} below.

\paragraph{The first correction.}
The leading curve treats the prime density as constant on the scale of
the block. The identity $1/\log(Xu)=1/(L+\log u)$ shows where the next term comes from. As $u$
varies, the density changes both the estimated number of partners and the weights in the average.
We collect these two effects in $j(t)$. Removing prime midpoints gives a further term $-C_2g(t)$.

To state the formula compactly, put $s=2t$, the target divided by $X$. Integrating $\log x$ twice
gives $G_0(x)=x^2(\tfrac12\log x-\tfrac34)$ for $x>0$, with $G_0(0)=0$. The calculation in
Section~\ref{sec:profile} gives
\begin{align}
 j(t)&=\frac2s\big[G_0(4-s)-G_0(4)+2G_0(2)+G_0(s-2)-G_0(s)
                +2(s-2)(\log s-1)\big],\notag\\
 g_1(t)&=j(t)-C_2g(t).\label{second}
\end{align}
The arguments $s-2$ and $4-s$ approach zero at opposite ends of the block. The corresponding
terms stay finite, but their second derivatives contain logarithms. These are the endpoint
singularities responsible for $16d^{-10}$ in \eqref{law}.

The next theorem separates two approximations. The comparison with the actual rows allows
exceptions. The expansion of the integral model holds at every position. We write $u\gg v$ or $v\ll u$
for a bound $v\le C u$ with a fixed positive constant, for nonnegative quantities, and $u\asymp v$ when
both bounds hold.

\begin{theorem}[Overlap profile]\label{analytic}
We have $P\sim 3X^2/L^2$. For each fixed $A>0$, outside $O_A(X/L^A)$
indices in $J$,
\begin{equation}\label{good}
 a_i\gg X/L^2,\qquad B_i/a_i=f_X(i)+O_A(X/L^A).
\end{equation}
For some continuous function $g_2$ on $[1,2]$, uniformly for all $i\in I$,
\begin{equation}\label{expand}
  (L/X) f_X(i)=g(t_i)+L^{-1}g_1(t_i)+L^{-2}g_2(t_i)+O(L^{-3}).
\end{equation}
\end{theorem}

The exceptional set in \eqref{good} may include a well-populated row with an unusual overlap. An
empty row necessarily belongs to it. Thus a small exceptional set controls the cost of fitting the
other rows without settling the representation question for each integer.

\paragraph{Which information must the controller store?}
If the controller may evaluate the functions
above, we can specify $(X/L)g$ or $f_X$ from the block length alone. Alternatively, we can use the
observed pairs to adjust a single multiplier $c$ of the known curve $g$. This lets us change its height
everywhere in the same proportion. To adjust its shape as well, we can add the known function $(X/L^2)j$
and still fit just one number. In $E_X(f_X)$ row $i$ receives $f_X(i)$, whereas in $E_X(cg)$ it
receives $c\,g(t_i)$. We compare these rules with the uncontrolled energy $\mathcal R$ and the best constant fit.
Since the best constant for $g$ is its mean $\bar g$, its squared error is the mean of $g^2$ minus the square
of that mean.

\begin{corollary}[Gains specified before and after the observations]\label{rules}
Let $\mathcal R=E_X(0)$ and $\bar g=5-2\log 2$.
Then
\begin{align}
 \mathcal R-h&\sim\frac{L^2}{9X}(106/3-32\log2),\qquad
 \eta_0^2=106/3-32\log 2-\bar g^2,\label{raw}\\
 E_X((X/L)g)-h&=O(1/X),\qquad
 E_X(f_X)-h=O_A(1/(XL^A))\quad(A>0).\label{fine}
\end{align}
Fitting a single coefficient of $g$ gives
\begin{equation}\label{one}
 X\big(\min_{c\in\R}E_X(cg)-h\big)
 \longrightarrow \tfrac19\min_{\alpha\in\R}\|g_1-\alpha g\|_2^2>0.
\end{equation}
With a fixed correction the same one-parameter fit satisfies
\begin{equation}\label{two}
 \min_{c\in\R} E_X\big(cg+(X/L^2)j\big)-h=O(1/(XL^2)).
\end{equation}
The minimizing coefficient in \eqref{two} equals $X/L-C_2X/L^2+O(X/L^3)$.
\end{corollary}

The minimum in \eqref{one} measures what remains of $g_1$ after subtracting the best multiple of $g$.
It is positive because the correction changes the two ends of the curve in different proportions.
Once we supply $j$ in \eqref{two}, the fitted coefficient can absorb all of $-C_2g$. We need no numerical
value of $C_2$ for this adjustment. These comparisons depend on the functions a controller can
evaluate. For a polynomial controller, approximating the reciprocal in $g$ already requires a degree
that increases with the desired accuracy.

\subsection{Scope and earlier work}
The author's earlier study of feedback tests for the binary Goldbach problem
already gives the block profile $g$ and the degree bounds at excess $O(1/X)$
\cite[Section 4.16, Theorems 4.16.1, 4.16.2 and 4.16.5]{vol}. Here we give a
self-contained proof. We derive the uniform expansion through $g_2$, compute both
constants in \eqref{law} and determine the degree at the finer tolerances in
\eqref{power}. A bound for the excess alone does not exclude a single unrepresented integer.

Bilokon~\cite[Theorem~2.2]{bilokon} counts shared summands by comparing a
Goldbach row with all preceding rows. His identity and the first equality
in \eqref{degreeid} both count the other occurrences of each summand.
Section~\ref{sec:past} applies the same control criterion to both counts. For
Bilokon's count the leading contributions of the two primes in a pair add up to
a quantity depending only on their sum. For the block count the split of that
sum between the two primes still matters. Proposition~\ref{thm:past} gives
the two sharp degree requirements side by side. Corollary~\ref{cor:reversal}
then asks which comparison gives the smaller error at a fixed degree. The
answer already changes when we allow a slope.

Two parts of the argument can be read independently. For the arithmetic, Section~\ref{sec:profile} uses
the circle method for binary prime sums as presented by Bhowmik and Grimmelt \cite{bg}. The
method estimates how many rows can depart substantially from the predicted profile. The reader
interested primarily in the controller can start with the finite problem in Proposition~\ref{stable} and take
\eqref{reduce} and \eqref{rms} as the input to the approximation proof.

The approximation problem involves two different ways of measuring error. The normalized
Chebyshev residual used in polynomial preconditioning \cite{bm} controls the largest error on an interval.
For squared error, Christoffel's variational principle relates the value at one point to the least
quadratic norm \cite{sim}. Here we also need to know how much information is lost by sampling.
Recovery from equally spaced points is studied in \cite{aps}. Our sample loses the prime midpoints and
some other rows. We compare norms directly on this incomplete grid. Sidi \cite{sidi} treats general
endpoint expansions of Legendre coefficients. We compute the relevant terms explicitly to retain
the constants in \eqref{law}.

\section{Finite quadratic forms}
We can answer two questions before estimating how often primes occur. For a given table of
pairs, when does the feedback loop settle down? If we restrict the gains to a polynomial, how can
we tell whether a proposed fit is the best one? The answers work for any finite set of nonprime
midpoints $i\ge2$.

Write $y_i=(1+B_i)/D_i$ and $b_i=a_i/D_i$. The first number is the error with the controller
switched off. The second tells us how much that error decreases when we increase the gain by
one unit. Thus $z_i=y_i-b_i k_i$. On a represented row this is also $b_i(k_i^\circ-k_i)$. A gain error of the
same size in two rows therefore enters the energy with possibly different weights $b_i^2$.

\begin{proposition}[Energy and stability]\label{stable}
The system $x_{n+1}=zz^{\mathsf T}x_n$ is asymptotically stable exactly
when $E_X(k)<1$, or equivalently when $D^2-vv^{\mathsf T}$ is positive definite. Moreover,
\[
 E_X(k)=h+\sum_{i\in S}(y_i-b_i k_i)^2,\qquad \min_{k\in\R^J} E_X(k)=h .
\]
\end{proposition}
\begin{proof}
The first update sends every state to a multiple of $z$. On this line the next update sends $z$
to $z(z^{\mathsf T}z)=E_X(k)z$. Hence $x_n=E_X(k)^{n-1}zz^{\mathsf T}x_0$ for $n\ge1$. Every state tends to zero
if $E_X(k)<1$. If $E_X(k)\ge1$, the initial state $x_0=z$ never decays.

To see where the matrix comes from, take a test vector $u$ and change variables to $w=Du$.
Since $v=Dz$, we obtain
\[
 u^{\mathsf T}(D^2-vv^{\mathsf T})u
 =\|Du\|^2-(v^{\mathsf T}u)^2
 =\|w\|^2-(z^{\mathsf T}w)^2.
\]
Every $D_i$ is positive, so $w$ ranges over all nonzero vectors as $u$ does. Positive definiteness means
that this difference is positive for every such vector. By Cauchy's inequality the largest possible
ratio $(z^{\mathsf T}w)^2/\|w\|^2$ is $\|z\|^2$, attained at $w=z$ when $z\ne0$. For $z=0$ positivity is
immediate.

Finally each empty row has $a_i=B_i=0$ and contributes one. Choosing $k_i=k_i^\circ$ on $S$ makes
every other contribution zero.
\end{proof}

\paragraph{Fitting the gains.}
How much freedom do we lose by using one polynomial? For a straight line,
changing the intercept or slope moves the vector of corrections $bk=(b_i k_i)_i$ in just two directions,
$(b_i)_i$ and $(b_i t_i)_i$. Their span consists of every linear combination of these two vectors. The best
fit is the point in this span nearest to $y$. At that point the residual is perpendicular to both
directions. The same geometry works for any number of coefficients.

\begin{proposition}[Fitting on a finite sample]\label{fit}
The minimum in \eqref{delta} is attained. For a linear family
of gains a fit $k_*$ is optimal if and only if $y-bk_*$ is orthogonal to every fitted vector $bk$, where
products are coordinatewise. Then
\[
 E_X(k)=E_X(k_*)+\sum_{i\in S}b_i^2(k_i-k_{*,i})^2.
\]
For a single shape $s$, write $f_i=b_i s_i$, $Q=\sum f_i^2$ and $C=\sum y_i f_i$. When $Q>0$,
\[
 E_X(cs)=\mathcal R-C^2/Q+Q(c-C/Q)^2 .
\]
If $Q=0$ all coefficients are equivalent.
\end{proposition}
\begin{proof}
The vectors $bk$ form a finite-dimensional subspace. Projecting $y$ orthogonally onto it gives
a nearest vector $bk_*$. To see why orthogonality is necessary, try adding a small multiple of any
admissible gain $u$. With $r=y-bk_*$ we have
\[
 E_X(k_*+\varepsilon u)
 =\|r\|^2-2\varepsilon r^{\mathsf T}(bu)+\varepsilon^2\|bu\|^2 .
\]
If the linear term were nonzero, one sign of $\varepsilon$ would improve the fit for sufficiently small
$|\varepsilon|$. Conversely, when it vanishes in every direction, take $u=k-k_*$ and $\varepsilon=1$ to obtain
the stated identity. For $k=cs$ the energy is $\mathcal R-2cC+c^2Q$. Complete the square when $Q>0$. When $Q=0$,
every $f_i$ vanishes.
\end{proof}

For degree $d$ it suffices to test the $d+1$ directions $(b_i t_i^j)_i$, $0\le j\le d$. The identity shows
that any two optimal gains agree on $S$, because $b_i>0$ there. If $|S|\ge d+1$, the difference of
the two polynomials has too many roots to be nonzero. If $1\le |S|\le d+1$, interpolation through
the points $(t_i,(L/X)k_i^\circ)$ gives a polynomial of degree at most $|S|-1$ and hence $\Delta_d=0$. This
explains why a quadratic suffices for the three rows in Table~\ref{opening}. If $S$ is empty, choose zero.

The best polynomial loop of degree at most $d$ has energy $h+\Delta_d$. Whenever $\Delta_d<1$, it is
stable exactly when $h=0$. Taking $X=2^m$ gives consecutive blocks covering all sufficiently
large even integers. If $\Delta_d<1$ eventually, stability on every sufficiently late block is equivalent to
there being only finitely many exceptions to the prime-pair representation. The omitted prime
midpoints already give diagonal pairs.

\paragraph{Counting a shared prime.}
We can compute the overlaps by reading the same table in reverse.
For each prime, list the rows that contain it. In Table~\ref{opening} the prime $5$ occurs in all three rows and
$7$ occurs in two. The row for $12=5+7$ therefore receives two contributions from $5$ and one from $7$.
This way of counting also bounds the damage from rows where we have only a rough estimate
of the gain.

\begin{lemma}[Incidence and finite error budget]\label{budget}
Write $m=|J|$ and $d_p=\#\{i\in J:p\in P_i\}$. Then
\begin{equation}\label{degreeid}
 B_i=\sum_{p\in P_i}(d_p-1),\qquad \sum_p d_p=2P,\qquad
 \sum_{i\in J}B_i=\sum_p d_p(d_p-1).
\end{equation}
Suppose $P>0$, $|k_i|\le K$ on $J$, and $|B_i-k_i a_i|\le E a_i$ on $G\subseteq S$, with $E,K\ge0$. Then
\begin{equation}\label{budgeteq}
 0\le E_X(k)-h\le
 |G|\left(\frac{1+E}{P}\right)^2+
 (|S|-|G|)\left(\frac{2m+1+K}{P}\right)^2 .
\end{equation}
\end{lemma}
\begin{proof}
Each $p\in P_i$ belongs to $d_p-1$ other rows. Counting all prime occurrences gives two per
pair. Counting ordered pairs of distinct rows containing $p$ gives $d_p(d_p-1)$. These are the three
identities in \eqref{degreeid}.

On $G$ the gain tracks the overlap per pair $B_i/a_i$ to within $E$, so $|1+B_i-k_i a_i|\le (1+E)a_i$
since $a_i\ge1$. On $S\setminus G$, each of the $2a_i$ primes can occur in at most $m-1$ other rows. Thus
$B_i\le 2(m-1)a_i$ and the numerator in \eqref{energy} is at most $(2m+1+K)a_i$ in absolute value. Divide
both bounds by $D_i\ge Pa_i$, square and sum over the two groups using Proposition~\ref{stable}.
\end{proof}

\subsection{An explicit polynomial}
Can we choose a polynomial before seeing the table? For $d\ge1$ we can reproduce the linear part $8-2t$
of $g$ exactly. The difficulty is the reciprocal. Multiplying the error by $t$ turns it into a
polynomial
\[
 R(t)=t\big(g(t)-p(t)\big)=8t-2t^2-2-tp(t)
\]
of degree at most $d+1$ with $R(0)=-2$. Conversely every such $R$ gives a polynomial $p$ by division
by $t$. We want $R$ as small as possible on $[1,2]$ while fixing its value at a point outside the interval.

The substitution $x=3-2t$ maps the interval onto $[-1,1]$ and the outside point to $3$. The
Chebyshev polynomial defined by $T_n(\cos\theta)=\cos(n\theta)$ oscillates between $-1$ and $1$ on this interval.
Scaling it to give the prescribed value at $3$ leads to the classical construction in \cite[Section 3]{bm}.

\begin{proposition}[Weighted minimax gain]\label{cheb}
For $d\ge1$ put $n=d+1$. The function
\begin{equation}\label{chebform}
 p_d(t)=8-2t-\frac2t\left(1-\frac{T_n(3-2t)}{T_n(3)}\right)
\end{equation}
extends to a polynomial in $\Pi_d$. It uniquely minimizes $\max_{1\le t\le2}t|g(t)-p(t)|$ over $\Pi_d$. The
minimum is $2/T_n(3)$ and $\|g-p_d\|_\infty\le4\rho^{-d-1}$.
\end{proposition}
\begin{proof}
The bracket vanishes at zero, so division gives a polynomial of degree at most $n-1$. Its
weighted error is $-2T_n(3-2t)/T_n(3)$. At the ordered points $t_j=(3-\cos(j\pi/n))/2$, $0\le j\le n$, the
numerator takes the values $-2$ and $2$ alternately. At a positive maximum, any competitor with
no larger maximum absolute error must have $p(t_j)\ge p_d(t_j)$, since increasing the gain decreases
the signed error. At a negative minimum we get the reverse inequality. Thus the signs of $p-p_d$
alternate, allowing zeros.

Strict alternation forces a root in each of the $n$ gaps. If a node is itself a root, divide by
the corresponding linear factor and delete the node. Division reverses the signs on one side,
preserving weak alternation on the shortened list. By induction any nonzero difference would
have degree at least $n$, whereas $p-p_d$ has degree at most $n-1$. Hence $p=p_d$.

Finally the recurrence $T_{n+1}(3)=6T_n(3)-T_{n-1}(3)$ has characteristic roots $3\pm2\sqrt2=\rho^{\pm1}$.
Since $T_0(3)=1$ and $T_1(3)=3$, $2T_n(3)=\rho^n+\rho^{-n}$. Dividing the weighted bound by $t\ge1$ gives
the claimed uniform error.
\end{proof}

This design controls the worst weighted error on a whole interval. The least-squares fit minimizes
the sum of squared errors on the observed rows and generally gives a different polynomial.
To use the explicit design in Lemma~\ref{budget}, separate the two sources of error on $G$ by writing
\[
 \left|\frac{B_i}{a_i}-\frac XL p_d(t_i)\right|
 \le \left|\frac{B_i}{a_i}-\frac XL g(t_i)\right|
       +\frac XL\,|g(t_i)-p_d(t_i)|.
\]
If the first term is at most $E$, the allowance in \eqref{budgeteq} becomes $E+4(X/L)\rho^{-d-1}$. Since
$\|g\|_\infty=4$, we can take $K=(X/L)(4+4\rho^{-d-1})$. It remains to estimate the first term from the
distribution of primes.

\section{From prime sums to a smooth profile}\label{sec:profile}
\setlength{\abovedisplayskip}{8pt plus 2pt minus 3pt}
\setlength{\belowdisplayskip}{8pt plus 2pt minus 3pt}
Why should the ideal gain depend mainly on the position of a row? Consider an actual pair $p+q=2i$.
As in Table~\ref{opening}, we can keep $p$ fixed and ask which other rows use it. Each such row
supplies a different partner for $p$. By \eqref{degreeid}, on a represented row
\[
 \frac{B_i}{a_i}
 =2\left(\frac{1}{2a_i}\sum_{p\in P_i}(d_p-1)\right).
\]
We are averaging the number of other rows that use a given prime. The factor two converts the
average per prime into an average per pair.

First look only at the size constraint $2X\le p+q<4X$. For $p=Xu$, the scaled partner $q/X$
must lie between $\max(0,2-u)$ and $4-u$. The length of this interval $\ell(u)=2-(u-2)_+$ stays
at two until $u=2$. Beyond that point the requirement that the partner be positive shortens the
interval. Counting primes at density $1/L$ suggests about $(X/L)\ell(u)$ partners. If the primes in
row $i$ were spread uniformly over $0\le u\le 2t_i$, twice the average length at position $t$ would be
\[
 \frac1t\int_0^{2t}\ell(u)\,du
 =\frac{4t-\tfrac12(2t-2)^2}{t}=8-2t-2/t=g(t).
\]
The subtracted triangle has base and height $2t-2$. Its area contains the constant term $2$, which
becomes $-2/t$ in the gain.

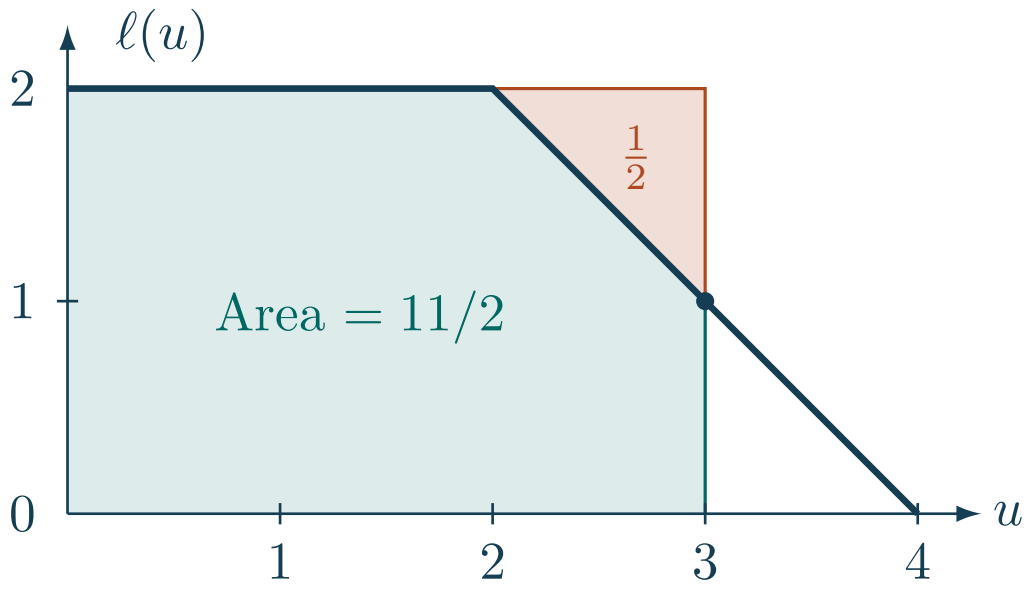
\begin{center}
\begin{minipage}[c]{0.49\linewidth}
\centering
\setlength{\unitlength}{1pt}
\begin{picture}(202,112)
\small
\color{sea!13}\polygon*(20,14)(20,94)(100,94)(140,54)(140,14)
\color{warm!18}\polygon*(100,94)(140,94)(140,54)
\linethickness{0.6pt}\color{sea}
\put(140,14){\line(0,1){40}}
\color{warm}\polyline(100,94)(140,94)(140,54)
\put(127,81){\makebox(0,0){$\frac12$}}
\color{blue}\linethickness{0.5pt}
\put(20,14){\vector(1,0){172}}
\put(20,14){\vector(0,1){92}}
\multiput(60,12)(40,0){4}{\line(0,1){4}}
\put(14,14){\makebox(0,0)[r]{$0$}}
\put(14,54){\makebox(0,0)[r]{$1$}}
\put(14,94){\makebox(0,0)[r]{$2$}}
\put(18,54){\line(1,0){4}}
\put(60,5){\makebox(0,0){$1$}}
\put(100,5){\makebox(0,0){$2$}}
\put(140,5){\makebox(0,0){$3$}}
\put(180,5){\makebox(0,0){$4$}}
\put(197,14){\makebox(0,0){$u$}}
\put(29,104){\makebox(0,0)[l]{$\ell(u)$}}
\linethickness{1.25pt}\polyline(20,94)(100,94)(180,14)
\put(140,54){\circle*{3.4}}
\color{sea}\put(75,51){\makebox(0,0){Area $=11/2$}}
\end{picture}
\end{minipage}\hfill
\begin{minipage}[c]{0.49\linewidth}
For a target halfway through the block, $t=3/2$.
We average $\ell$ up to $u=2t=3$. The rectangle
has area $3\cdot2=6$. Removing the upper triangle
leaves $6-1/2=11/2$. Dividing by the width $3$
gives the mean length per summand. Doubling
it gives the predicted scaled gain $g(3/2)=11/3$
per pair.
\end{minipage}
\end{center}

Two counts will make this argument precise. To find the distribution of the primes in one
row, count solutions of $p+q=2i$ with $p$ in a shorter interval. To find how many partners of a
fixed $p$ we must discard, count solutions of $2w-q=p$ with $w$ a prime midpoint. Both counts
are Fourier coefficients. To see the counting mechanism, let $e(t)=\exp(2\pi\mathrm i t)$. For any integer $m$
the oscillations cancel over a full period unless the frequency is zero,
\[
  \int_0^1 e(m\alpha)\,d\alpha=
  \begin{cases}1,&m=0,\\0,&m\ne0.\end{cases}
\]
In a product of sums of exponentials, each ordered pair contributes $e((ap+bq)\alpha)$. Multiplying
by $e(-n\alpha)$ makes the frequency $ap+bq-n$. Integration therefore counts exactly the pairs with $ap+bq=n$.
For instance, with $a=b=1$ the coefficient at $16$ counts $(3,13),(13,3),(5,11),(11,5)$
when both summands range over the full interval. This is $2a_8$, since order matters in the product.
The next lemma replaces this count by its integral model, with a factor accounting for restrictions
modulo primes. The indicator $\one_V$ equals one on $V$ and zero outside it.

\begin{lemma}[Two binary prime sums]\label{binary}

Write $e(t)=\exp(2\pi\mathrm i t)$. For an interval $U\subset[0,4X]$ put
\[
 S_U(\alpha)=\sum_{\substack{p\in U\cap\mathbb P\\p\ge3}}e(p\alpha),
 \qquad V_U(\beta)=\int_U\lambda(x)e(x\beta)\,dx .
\]
Let $V=[0,4X]$ and $(a,b)=(1,1)$ or $(2,-1)$. For every fixed $K>0$, the coefficient of $e(n\alpha)$ in
$S_U(a\alpha)S_V(b\alpha)$
equals
\begin{equation}\label{local}
 \mathfrak S_{a,b}(n)\int_U\lambda(x)\lambda((n-ax)/b)
              \mathbf 1_V((n-ax)/b)\,dx+O_K(X/L^K)
\end{equation}
for $1\le n\le4X$ of the respective parity outside $O_K(X/L^K)$ integers. The bounds are uniform in $U$,
though the exceptional set may depend on it. For even $n$ in the first problem and odd $n$ in the
second, the factor is
\[
 \mathfrak S_{a,b}(n)=
 2C_2\prod_{\substack{\ell\mid n\\\ell>2}}
                 \frac{\ell-1}{\ell-2}.
\]

\end{lemma}
\begin{proof}
The Fourier integral runs over a circle since all frequencies are integers. At a fraction $c/d$
with small denominator, primes in the same residue class modulo $d$ have exactly the same phase.
Near this fraction write $e(p\alpha)=e(pc/d)e(p\beta)$, where $\beta=\alpha-c/d$. We count primes by residue
class and retain the variation within each class through the integral $V_U(\beta)$. Away from these
fractions we use cancellation. The two regions are called the major and minor arcs, respectively.
Here $(c,d)$ denotes the greatest common divisor, so $(c,d)=1$ says that the fraction is in lowest
terms. In this argument $d$ is a denominator, independent of the degree of the controller.

We use the Siegel--Walfisz and Vinogradov--Vaughan estimates as stated in \cite[Section 4, (4.1) and Proposition
4.1]{bg}. The parameter $R$ limits the denominators we treat separately. We choose a
large power of $L$ so that the errors left after summing over them fit the prescribed accuracy $X/L^K$.
Take $R=L^{10K+40}$ and major arcs $\alpha=c/d+\beta$ with $(c,d)=1$, $d\le R$ and $|\beta|\le R/(4dX)$. On
the complement, Dirichlet approximation with bound $\lfloor4X/R\rfloor$ supplies a reduced fraction with
$R<d\le 4X/R$ and error at most $1/(d(\lfloor4X/R\rfloor+1))<1/d^2$.

\emph{The minor arcs.}
It suffices to bound the factor over the full interval $V$ uniformly, since the
other factor has a small mean square. The Vinogradov--Vaughan estimate for all prefixes up to $4X$,
removal of the higher prime powers and partial summation with $\lambda$ to undo the logarithmic
weights give
\[
 \sup_{\rm minor}|S_V(b\alpha)|
 \ll (X/\sqrt R+X^{4/5})L^4 .
\]
Since $\int_0^1|S_U(a\alpha)|^2\,d\alpha\le4X$, Bessel's inequality bounds the sum of squared minor-arc errors by
$O(X^3L^8/R)$. Indeed, these errors are Fourier coefficients of the product restricted to the minor
arcs. Their squared sum is bounded by the integral of the squared modulus of the product. Bound
the second factor by its maximum and integrate the square of the first. Every error above $X/L^K$
in modulus uses at least $X^2/L^{2K}$ of this bound. Dividing the total bound by this cost limits the
number of exceptions.

\emph{The major arcs.}
Multiplying $c/d$ by $s$ reduces its denominator to $d_s=d/(d,|s|)$. There are $\varphi(d_s)$
residue classes coprime to this denominator. Their phases at the central fraction sum to $\mu(d_s)$,
where $\mu$ is the M\"obius function. It is zero on multiples of a prime square and $(-1)^r$ on
products of $r$ distinct primes. The prime count in each of these classes has the same main term
by Siegel--Walfisz. The primes dividing $d_s$ contribute at most $O(\log(2d_s))$. For $s=a,b$ and either
interval $U'$, summing over the remaining classes gives on a major arc
\[
 S_{U'}(s\alpha)=\frac{\mu(d_s)}{\varphi(d_s)}V_{U'}(s\beta)
                      +O_{K,D}(X/L^D)
\]
for any fixed $D$. Indeed, apply Siegel--Walfisz above $X/L^{D'}$ and partial summation, taking $D'$
large enough to absorb the discarded initial segment, the number of classes and the factor $1+X|\beta|$.
The total arc length is $O(R^2/X)$ and the arcs are disjoint for large $X$. Taking $D>21K+90$
makes the integrated error $O(X/L^{K+1})$. Summation over $c$ leaves the coefficient
\[
 b_d(n)=\frac{\mu(d_a)\mu(d)}{\varphi(d_a)\varphi(d)}c_d(n),
\]
where $c_d(n)=\sum_{1\le c\le d,\ (c,d)=1}e(-nc/d)$ is the Ramanujan sum. The remaining integral involves
$V_U(a\beta)V_V(b\beta)e(-n\beta)$.
Extending it to the real line gives the continuous version of our coefficient
calculation. Fourier inversion imposes $ax+by=n$, so $y=(n-ax)/b$ and the Jacobian $1/|b|$ is
one. This gives the integral in \eqref{local}. Both transforms are $O(\min(X,|\beta|^{-1}))$ by bounded
variation. Completing the integral costs $O(Xd/R)$ before multiplication by $|b_d(n)|$. Since
$\varphi(d_a)=\varphi(d)$ on
the squarefree support and $\sum_{1\le n\le4X}|c_d(n)|\le4X\tau(d)$ by the divisor formula
($\tau(d)$ counts the positive divisors of $d$), the total absolute
cost, summed over $n$, of completing the integrals for $d\le R$
and adding the missing terms for $d>R$ is
\[
 \ll X^2\sum_{d\ge1}\frac{\tau(d)}{\varphi(d)^2}\min(d/R,1)
 \ll X^2R^{-1/2}.
\]
The last step uses $\sum_d\sqrt d\,\tau(d)/\varphi(d)^2<\infty$. At threshold $X/L^K$, the completion and series
errors exclude $O(XL^K/\sqrt R)$ integers by Markov's inequality. The minor arcs exclude $O(XL^{2K+8}/R)$.

Finally the series $\sum_d b_d(n)$ factors over primes by multiplicativity. At an odd prime $\ell$ the
factor is $1+c_\ell(n)/(\ell-1)^2$. Here $c_\ell(n)=-1$ unless $\ell\mid n$, when it is $\ell-1$. The first
choice gives the product $C_2$, and each odd prime divisor of $n$ changes its own factor by the ratio
$(\ell-1)/(\ell-2)$.
For $a=1$ the factor at two is $1+c_2(n)=2$ on even $n$. For $a=2$ it is $1-c_2(n)=2$ on odd $n$,
giving the same factor.
\end{proof}
\begin{proof}[Proof of Theorem~\ref{analytic}]
\emph{Endpoint degrees.}
We start with a single prime and count all the rows in
which it can occur. For odd primes $p\le4X$ put $d_p=\#\{j\in J:p\in P_j\}$. The number of odd
primes $q$ with $2X\le p+q<4X$ is the first integral in $F_X(p)$ up to $O_K(X/L^K)$ uniformly in $p$, by
the prime number theorem with logarithmic savings. Subtract the pairs with prime midpoint by
applying \eqref{local} to $U=[X,2X)$, $(a,b)=(2,-1)$, $n=p$. In this application the first prime in the
lemma is $w$ and the other is the partner $q=2w-p$ of the fixed prime $p$. This gives the second
integral in \eqref{profile} with the factor $2C_2(p-1)/(p-2)$. Discarding $p\le L^{K+2}$ allows replacement by
$2C_2$. Hence
\begin{equation}\label{deg}
 d_p=F_X(p)+O_K(X/L^K)
 \quad\text{outside } O_K(X/L^K)\text{ primes}.
\end{equation}
The diagonal $p=q$ was removed with the prime midpoints. The prime $2$ occurs in no row of $J$
for $X\ge5$.

\emph{From endpoints to rows.}
Next we need the distribution of primes within each row. An estimate
for a single cutoff $y$ could fail for a different set of rows at each $y$. We therefore choose finitely
many cutoffs first and control the gaps between them afterwards. Take $A\ge1$, $D=A+5$, $K=3D$
and apply \eqref{local} with $(a,b)=(1,1)$ and $U=[0,y]$ at a mesh of $O(L^D)$ points including $0,4X$,
with gaps at most $X/L^D$. The union of the exceptional sets has size $O_A(XL^{D-K})$. Outside
this union, simultaneously at all mesh points,
\[
 \#(P_i\cap[0,y])=\mathfrak S_{1,1}(2i)M_i(y)+O_A(X/L^K).
\]
The identity counts both orientations and $i$ is nonprime. On $i/2\le p\le3i/2$ both $p$ and $2i-p$
are comparable with $X$. Thus $M_i(4X)\gg X/L^2$. Since $\mathfrak S_{1,1}(2i)\ge2C_2$, the last mesh point gives
$2a_i\gg X/L^2$.

Now divide the count at $y$ by the count at $4X$. The arithmetic factor $\mathfrak S_{1,1}(2i)$ is common
to both main terms and cancels. It can strongly affect the number of pairs while leaving their
relative distribution almost unchanged. Monotonicity and $M_i(y')-M_i(y)\ll y'-y$ for $y'\ge y$
give
\[
 \sup_{0\le y\le4X}\left|
 \frac{\#(P_i\cap[0,y])}{2a_i}-\frac{M_i(y)}{M_i(4X)}\right|
 \ll_A L^{2-D}.
\]
This estimate also controls weighted averages. The total variation of a function is the supremum,
over all partitions, of the sum of its absolute changes along the partition. Both the largest absolute
value and the total variation of $F_X$ on $[0,4X]$ are $O(X)$, since $F_X$ integrates translates of the
bounded function $\lambda$ of bounded variation. Partial summation therefore replaces
$a_i^{-1}\sum_{p\in P_i}F_X(p)$
by $f_X(i)$ with error $O_A(XL^{2-D})$. In using $B_i=\sum_{p\in P_i}(d_p-1)$ and \eqref{deg}, each exceptional
prime can occur only once in the row and costs at most $O(X)$ before division by $a_i$. The subtraction
of the row itself, the ordinary errors and the exceptional primes therefore add at most
$O_A(1+X/L^K+X^2/(a_iL^K))$.
This proves \eqref{good}.

\emph{Uniform expansion.}
We can now refine the triangle calculation by allowing the density $\lambda$ to
vary with the size of each summand. A scaled prime variable $v$ contributes the factor
$L/\log(Xv)=1/(1+\log v/L)$
above the cutoff. The usual power expansion is useful for fixed $v$ but fails to be
uniform near zero. We need an error that remains small after integration over all $v$, including
that region. Put $Z(v)=L\lambda(Xv)$, $a=\log v$ and $b=\log w$. For $v,w>0$ and $L\ge2$,
\[
 \left|Z(v)Z(w)-1+\frac{a+b}{L}-\frac{a^2+ab+b^2}{L^2}\right|
 \le\frac{160}{L^3}(1+|a|+|b|)^5.
\]
Indeed, above both cutoffs, $Z(v)=1-aZ(v)/L$ and $|Z(v)|\le 1+|a|$, with the same identities
for $w$. Repeated substitution gives the signed remainder
$-[a^3Z(v)+b^3Z(w)+a^2b Z(v)Z(w)+ab^2Z(w)]/L^3$.
If either argument lies below the cutoff, the product vanishes and $L\le2+|a|+|b|$,
which gives the same bound. Setting $w=1$ gives the one-factor expansion. In the integrals
below the fifth moments of the translated and reflected logarithms are uniformly bounded, since
$\int_0^4|\log v|^5\,dv<\infty$.

Write $H(u)=-\int_{(2-u)_+}^{4-u}\log v\,dv$ for $0\le u\le4$. Since the allowed interval for the scaled
midpoint has length $\ell(u)/2$,
\begin{align*}
 \frac L X F_X(Xu)
    &=\ell(u)+\frac{H(u)-C_2\ell(u)}{L}+\frac{H_2(u)}{L^2}+O(L^{-3}),\\
 H_2(u)&=\int_{(2-u)_+}^{4-u}\log^2v\,dv
       +2C_2\int_{\max(1,u/2)}^2\big(\log w+\log(2w-u)\big)\,dw .
\end{align*}
Both coefficient functions are continuous, as their primitives have finite limits at zero.

\emph{The total number of pairs.}
The total $P$ fixes the normalization of every row. Here we need
only the leading term, so the prime number theorem in fixed progressions suffices. Before deleting
prime midpoints, uniform prime counts on prefixes of $[0,4X]$ give $(X/L)(\ell(p/X)+o(1))$ partners
for each odd prime $p<4X$. Summing over $p$ gives $(6+o(1))X^2/L^2$, since $\int_0^4\ell(u)\,du=6$.

Why does deleting prime midpoints leave this leading term unchanged? If the midpoint is
a large prime, then $p+q$ has no small odd prime divisor. We estimate how rarely all these
divisibility tests fail at once. Fix a nonempty finite set $T$ of odd primes and take $p>\max T$
prime. Each divisibility condition selects one of the $\ell-1$ nonzero residue classes for $q$ modulo $\ell$.
Hence the limiting mean number of divisors from $T$ is $W=\sum_{\ell\in T}1/(\ell-1)$. The prime number
theorem for the moduli $\ell$ and $\ell\ell'$ with $\ell\ne\ell'$ in $T$ gives, uniformly in $p$,
\[
 \frac L X\sum_{\substack{q<4X\\q\text{ odd prime}}}
 \left(\sum_{\ell\in T}\one_{\ell\mid p+q}-W\right)^2
 =4\sum_{\ell\in T}\left(\frac1{\ell-1}-\frac1{(\ell-1)^2}\right)+o(1).
\]
The cross terms cancel in the limit because the two residue conditions specify one reduced class
modulo $\ell\ell'$. If $(p+q)/2$ is prime in $[X,2X)$ and $X>\max T$, the square is $W^2$. The right side is
at most $4W+o(1)$, so for each such $p$ we delete at most $(4/W+o(1))X/L$ partners. The finitely
many smaller $p$ contribute $O_T(X/L)$ pairs. The sum of reciprocals of primes diverges, so taking $X\to\infty$
first and then $W\to\infty$ shows that the deleted pairs have total size $o(X^2/L^2)$. The
remaining ordered count is $2P$, as required.

\emph{Averaging over the two summands.}
Let $\avg{\cdot}$ denote the uniform mean on $[0,s]$, $s=2t$. In
scaled coordinates the weight of $M_i$ is proportional to
\[
 L^2\lambda(Xu)\lambda(X(s-u))=
 1-\frac{w(u)}L+\frac{w_2(u)}{L^2}+O_{L^1}(L^{-3}),
\]
where $w=\log u+\log(s-u)$ and
$w_2=\log^2 u+\log u\,\log(s-u)+\log^2(s-u)$.
Here $O_{L^1}(L^{-3})$
bounds the integral of the absolute error. Write $W_s(u)=L^2\lambda(Xu)\lambda(X(s-u))$. In these variables
\eqref{profile} is the weighted mean
\[
 \frac{L}{X}f_X(i)
 =2\frac{\avg{[(L/X)F_X(Xu)]W_s(u)}}{\avg{W_s(u)}},
 \qquad s=2t_i .
\]
The denominator is $1-\avg w/L+O(L^{-2})$. Its reciprocal contributes $+\avg w/L$ at first order, cancelling
the effect of any constant shift of $w$. The change due to the distribution of summands therefore
depends on how $\ell$ and $w$ vary together. Their covariance is the mean of their product minus the
product of their means. Inserting both expansions through order $L^{-2}$ proves
\eqref{expand} with leading term $2\avg{\ell}=g$ and
\[
 g_1=2\avg H-2\big(\avg{\ell w}-\avg\ell\avg w\big)-C_2g .
\]
The coefficient $g_2$ is continuous. Indeed, after $u=sv$ the integrands in each coefficient are
bounded by a constant times $1+\log^2v+\log^2(1-v)$, independently of $s\in[2,4]$, and are continuous
in $s$ for $0<v<1$. Finally $G_0''(x)=\log x$ and $G_0'(0+)=0$ give
\begin{align*}
 \int_0^sH(u)\,du&=G_0(4-s)-G_0(4)+G_0(2),\\
 \int_2^s (u-2)w(u)\,du&=(s-2)(s\log s-s)-G_0(s)+G_0(2)+G_0(s-2).
\end{align*}
Substitution of $\ell(u)=2-(u-2)_+$ and $\avg w=2(\log s-1)$ yields \eqref{second}.
\end{proof}

\subsection{The cost of fitting one direction}
To compare a proposed gain with the ideal one, express both in the same units as $g$. We also want
a squared norm that approaches an integral on $[1,2]$. Adjacent sample points are $1/X$ apart, so
we write $\|u\|_S^2=X^{-1}\sum_{i\in S}|u_i|^2$, even when some rows are absent. The scaled ideal gain and the
weight of each row are
\[
 r_i=\frac{L(1+B_i)}{Xa_i},\qquad \omega_i=P b_i=1+O(1/P)\qquad(i\in S).
\]
For the proposed gain $k_i=(X/L)p_i$, we have
\[
 z_i=b_i\left(\frac{1+B_i}{a_i}-k_i\right)
     =\frac{X}{LP}\,\omega_i(r_i-p_i),\qquad
 \omega_i=\frac{Pa_i}{1+Pa_i}.
\]
This explains the role of $Pa_i$ in the original normalization. Once the gain is expressed per pair,
even a row with only one pair has weight at least $P/(P+1)$, and no row has weight above one.
In $X(E_X-h)$, squaring $X/(LP)$ accounts for two powers of $X$. One more comes from writing
the sum as $X$ times the sample mean, and the last from the factor multiplying the excess. Thus
for $P>0$ we obtain
\begin{equation}\label{reduce}
 X\big(E_X((X/L)p)-h\big)
   =\frac{X^4}{L^2P^2}\|\omega(r-p)\|_S^2,\qquad
 \frac{X^4}{L^2P^2}\sim\frac{L^2}{9}.
\end{equation}
The identity holds for any sampled values $p_i$. How accurately must we know $r_i$? To keep the first
two corrections it will suffice to make the root mean square remainder $O(L^{-3})$. By Theorem~\ref{analytic} we
may choose $G\subseteq S$ with $|J\setminus G|=O(X/L^8)$ and $|B_i/a_i-f_X(i)|=O(X/L^4)$ on $G$. On multiplying
by $L/X$, the last error becomes $O(L^{-3})$. The initial unit in the numerator of $r_i$ costs at most $L/X$
since $a_i\ge1$.

On $S\setminus G$ we have only the crude bound $r_i=O(L)$ from
\eqref{degreeid}. Its square is $O(L^2)$, but at most a fraction
$O(L^{-8})$ of the original rows contribute this much. Their contribution to the mean
square is therefore $O(L^{-6})$, just small enough. Combining the two estimates with \eqref{expand} gives
\begin{equation}\label{rms}
 \left\|r-g-\frac{g_1}L-\frac{g_2}{L^2}\right\|_S=O(L^{-3}),
 \qquad |I\setminus S|=O(X/L).
\end{equation}
Indeed, empty rows lie in the exceptional set in $J$, and the other removed indices are prime.
Sample means of fixed continuous functions on $S$, with divisor $X$, therefore converge to their
integrals on $[1,2]$.

\begin{proof}[Proof of Corollary~\ref{rules}]
The integral of $g$ is $\bar g$ and that of $g^2$ is $106/3-32\log2$ by direct integration.
Equations \eqref{reduce} and \eqref{rms} give \eqref{raw} and the assertion for $(X/L)g$. For $f_X$ use
Lemma~\ref{budget} with
exponent $A+8$ in \eqref{good}. The cap is $O(X/L)$ by \eqref{expand}, so the exceptional rows cost
$O_A(1/(XL^{A+4}))$ and the first term of \eqref{budgeteq} is smaller.

Can we remove the next error by adjusting the amplitude of $g$? The first correction in the
original gain units has size $X/L^2$, so put $c=X/L+\alpha X/L^2$. For each fixed $\alpha$, $X(E_X(cg)-h)$
converges to $\|g_1-\alpha g\|_2^2/9$ by \eqref{reduce} and \eqref{rms}. Convergence at three distinct values
gives coefficientwise
convergence of the quadratics. The limiting leading coefficient is $\|g\|_2^2/9>0$, so their
minima converge. The limiting minimum is itself positive. A zero minimum would give $g_1=\alpha g$
everywhere by continuity. Yet \eqref{second} gives $j(1)=6-12\log2$ and $j(2)=11/2-9\log2$, so
\[
 g(1)g_1(2)-g(2)g_1(1)=4j(2)-3j(1)=4.
\]
The multiple of $g$ cancels in this test. Each end of the interval would require a different adjustment
of the amplitude.

Once we supply the shape $j$ with its prescribed coefficient $X/L^2$, the remaining correction $-C_2g$
lies entirely in the direction we are free to fit. Choose $c_0=X/L-C_2X/L^2$. The scaled
profile is then $g+g_1/L$ and its error in \eqref{rms} after omitting $g_2/L^2$ is $O(L^{-2})$. This proves
\eqref{two}. By Proposition~\ref{fit} the change in energy from the optimum is
$(c-c_0)^2\sum_{i\in S} b_i^2 g(t_i)^2$, where $c$ is the
minimizing coefficient. The sum is asymptotic to $X\|g\|_2^2/P^2$. This gives $|c-c_0|=O(X/L^3)$.
\end{proof}

\section{The cost of a polynomial constraint}

Suppose we knew the ideal gain at every point of $[1,2]$. How much would we lose by keeping just $d+1$
coefficients? Equation~\eqref{reduce} tells us which error to measure. Up to a factor asymptotic to $L^2/9$,
the quantity $X\Delta_d$ is the least sum of squared errors in fitting the scaled ideal gains $r_i$ on
the represented rows, divided by $X$. In \eqref{rms} we found that these values follow the curve $g+g_1/L$
to first order. We shall first fit the curve on the whole interval and then ask how much the answer
changes when we see only the available rows.

\paragraph{What can one more coefficient correct?}
In the finite fit of Proposition~\ref{fit} the residual is
orthogonal to all the fitted directions. We can make the same calculation with functions by taking
the inner product to be
$\langle f,F\rangle=\int_1^2 f(t)F(t)\,dt$.
The simplest direction is the constant $1$. Once
we have fitted the mean, the linear direction $\sqrt3(3-2t)$ lets us adjust the slope without changing
that mean. It has integral zero and squared norm one. The Legendre polynomials continue this
construction. Each new direction has norm one and is orthogonal to every lower degree.

Call these directions $\phi_0,\phi_1,\ldots$. The component of a square-integrable function $f$ along $\phi_n$
has coefficient $c_n=\int_1^2 f(t)\phi_n(t)\,dt$. Keeping the first $d+1$ components gives the best polynomial
fit. The squared error is the sum of the squares of all the omitted coefficients, called the \emph{tail}.
Raising the degree from $d$ to $d+1$ therefore saves exactly $c_{d+1}^2$. We need the tails of two functions
because $g_1/L$, though small in size, may be harder to fit than $g$.

\begin{lemma}[The two approximation tails]\label{tails}
Let $\phi_n(t)=\sqrt{2n+1}\,\mathsf P_n(3-2t)$, with $\mathsf P_n$ the Legendre
polynomial normalized by $\mathsf P_n(1)=1$. Denote the coefficients of $g,g_1$ in this orthonormal basis by
$u_n,v_n$, respectively. As $d\to\infty$,
\begin{align}
 \sum_{n>d}u_n^2&\sim\pi\rho^{-2d-2},&
 \sum_{n>d}v_n^2&\sim16d^{-10},&
 \sum_{n>d}|u_nv_n|&=O(\rho^{-d}d^{-11/2}).\label{leg}
\end{align}
The degree-$m$ Legendre projection of $g_1$ has uniform error $O(m^{-4})$.
\end{lemma}
\begin{proof}
The change $x=3-2t$ sends $t=1$ to $x=1$ and $t=2$ to $x=-1$. After reversing the
limits we integrate with $dx/2$ on $[-1,1]$. Here $\mathsf P_n$ has squared norm $1/(2n+1)$, which explains
the factor in $\phi_n$. We use Rodrigues' formula, orthogonality and the bound $|\mathsf P_n(x)|\le1$ on this
interval \cite{dlmf}. The polynomials are complete by uniform polynomial approximation and density of
continuous functions in $L^2$.

\emph{The pole of the leading profile.}
In these coordinates $g=5+x-4/(3-x)$. For $n\ge2$ the
constant and linear parts are orthogonal to $\mathsf P_n$. Only the reciprocal contributes. Substituting
Rodrigues' formula $\mathsf P_n(x)=(2^n n!)^{-1}(\tfrac{d}{dx})^n(x^2-1)^n$
gives
\[
 u_n=-4\sqrt{2n+1}\,J_n,\qquad
 J_n=\frac12\int_{-1}^1\frac{\mathsf P_n(x)}{3-x}\,dx
   =\frac12\int_{-1}^1\left(\frac{1-x^2}{2(3-x)}\right)^n\frac{dx}{3-x}.
\]
In the last step we integrated by parts $n$ times, transferring the derivatives to $1/(3-x)$. The
zeros of order $n$ at both ends remove all boundary terms.

We can now read the geometric rate from the largest value of the quantity raised to the $n$th
power. With $\beta=\rho^{-1}=3-\sqrt8$ and $s_0=3-\beta=\sqrt8$ we have
\[
 \frac{1-x^2}{2(3-x)}=\beta-\frac{(x-\beta)^2}{2(3-x)}.
\]
The maximum is $\beta$ at $x=\beta$. A displacement of order $1/\sqrt n$ lowers the base by order $1/n$, so
this is the scale on which to examine the peak. Set $x=\beta+z/\sqrt n$ and divide the power by $\beta^n$.
The resulting factor is bounded by $\exp(-z^2/(8\beta))$ and tends to $\exp(-z^2/(2\beta s_0))$. Dominated
convergence and Gaussian integration give
\[
 J_n\sim\sqrt{\frac{\pi}{2ns_0}}\,\beta^{n+1/2},
 \qquad u_n^2\sim\frac{16\pi\beta}{s_0}\,\beta^{2n}.
\]
The sum starts at $n=d+1$ and the geometric ratio is $\beta^2$. Since $16\beta/(s_0(1-\beta^2))=1$, the first
constant in
\eqref{leg} is $\pi$.

\emph{The logarithms at the ends of the interval.}
The pole of $g$ lies outside the interval. In $g_1$ two
terms lose smoothness on the interval itself. In \eqref{second} we have $s=3-x$, so the arguments of $G_0(s-2)$
and $G_0(4-s)$ are $1-x$ and $1+x$. Each term tends to zero at the corresponding end,
but its second derivative has a logarithmic singularity. Taking the value of the multiplier $2/s$ at
each end gives the leading singular terms
\[
  \tfrac12(1-x)^2\log(1-x)+\tfrac14(1+x)^2\log(1+x).
\]
Let $R$ be the remainder after subtracting these two terms.

To calculate their coefficients and bound the remainder we need the same integral for $k=2$
and $k=3$. For integers $1\le k<n$ it is
\[
 \int_{-1}^1(1-x)^k\log(1-x)\,\mathsf P_n(x)\,dx
   =(-1)^{k+1}2^{k+1}(k!)^2\frac{(n-k-1)!}{(n+k+1)!}.
\]
Here is a way to integrate by parts without differentiating the logarithm repeatedly. After moving $j$
derivatives in Rodrigues' formula, the polynomial still has a factor $(1-x)^j$. Remove it by writing
$Q_j=((x^2-1)^n)^{(n-j)}/(1-x)^j$
for $0\le j\le n$, where the superscript in parentheses denotes a
derivative. Let $B_j$ be the integral of $(1-x)^kQ_j$ over $[-1,1]$ and $H_j$ the same integral with an
extra factor $\log(1-x)$. Differentiating $(1-x)^{k+1}Q_{j+1}$ and integrating, first without and then
with the logarithm, gives
\[
 B_j=(k-j)B_{j+1},\qquad H_j=(k-j)H_{j+1}+B_{j+1}.
\]
The factor $Q_{j+1}$ vanishes at $-1$ and the positive power of $1-x$ dominates the logarithm at $1$.
Thus the boundary terms vanish. At $j=k$ the first multiplier vanishes, so $B_0=\cdots=B_k=0$
and $H_k=B_{k+1}$. Iterating gives $H_0=k!(-1)^{n-k-1}(n-k-1)!B_n$. Since $Q_n=(-1)^n(1+x)^n$,
the substitution $u=(1+x)/2$ gives $B_n=(-1)^n2^{n+k+1}n!k!/(n+k+1)!$. Dividing $H_0$ by $2^nn!$
proves the integral identity.

\emph{Why the remainder contributes less.}
Replacing $2/s$ by its value at an endpoint leaves a
difference vanishing there. Multiplying $R$ by $3-x$ clears the denominator, so the two logarithms
now occur with factors $(1\pm x)^3$. The remaining terms are a polynomial and a polynomial times $\log(3-x)$.
The latter logarithm has a uniformly convergent power series with geometrically small
tails. By orthogonality and the integral identity with $k=3$, the coefficients $e_n$ of $(3-x)R$ are $O(n^{-6})$.

To recover the coefficients $R_n$ of $R$, use the Legendre recurrence. Multiplication by $x$ couples
only adjacent degrees, with coefficients between zero and one in the normalized basis. Hence
$3|R_n|\le |R_{n-1}|+|R_{n+1}|+|e_n|$.
For large $n$,
$3n^{-6}-(n-1)^{-6}-(n+1)^{-6}\ge n^{-6}/2$.
Choose $K$ so that $Kn^{-6}$ dominates $|R_n|$ at the first index of this range and $Kn^{-6}/2\ge |e_n|$
throughout. Since $R_n\to0$,
any positive maximum of $|R_n|-Kn^{-6}$ would occur at an interior index. The recurrence
would bound three times this maximum by twice itself. Thus $R_n=O(n^{-6})$.

\emph{Adding the two endpoint contributions.}
For $k=2$ the integral is $-32(n-3)!/(n+3)!$. Reflection
adds a factor $(-1)^n$ because $\mathsf P_n(-x)=(-1)^n\mathsf P_n(x)$. Thus
\[
 v_n=-16\sqrt{2n+1}\,\frac{(n-3)!}{(n+3)!}
          \left(\frac12+\frac{(-1)^n}{4}\right)+O(n^{-6}).
\]
The factorial ratio contributes six inverse powers of $n$. After normalization and squaring we obtain
a multiple of $n^{-11}$. The two ends reinforce each other for even $n$ and partially cancel for odd $n$.
The squared parenthesis has mean $5/16$ over the two parities. The alternating tail of $n^{-11}$ is $O(d^{-11})$,
whereas $\sum_{n>d} n^{-11}\sim d^{-10}/10$. This gives the constant $512(5/16)/10=16$. The mixed
bound follows from $u_n=O(\rho^{-n})$ and $v_n=O(n^{-11/2})$. Finally $\sum_{n>m}|v_n|\sqrt{2n+1}=O(m^{-4})$,
proving uniform approximation.
\end{proof}

For the combined curve the omitted coefficients are $u_n+v_n/L$. By Parseval's identity their
squared sum is the squared distance to $\Pi_d$. When we expand the squares, \eqref{leg} bounds the cross
term by $O(d^{-1/2})$ times the geometric mean of the two main terms. Since that mean is at most
half their sum, the relative error tends to zero even where the contributions are comparable. We
obtain
\begin{equation}\label{continuous}
 \dist_2(g+g_1/L,\Pi_d)^2
 \sim \pi\rho^{-2d-2}+\frac{16}{L^2d^{10}}\qquad(d\to\infty).
\end{equation}

\paragraph{What do we lose by observing only some rows?}
A polynomial chosen after seeing the
sample might fit the available points very well and have a large error in the gaps. To rule this
out we need a comparison valid for \emph{every} candidate of the allowed degree. The factor $1/t$ in the
next lemma comes from the leading profile. For every polynomial $p$, $t(g-p)=8t-2t^2-2-tp$ is
itself a polynomial. We can therefore control the fitting error by studying functions of the form $q/t$.

\begin{lemma}[Sampling after deletion]\label{sample}
For any set $S\subseteq I$ with $|I\setminus S|=O(X/L)$ and $q\in\Pi_n$, $n\ge1$,
\begin{equation}\label{norm}
 \|q/t\|_S^2=\left(1+O\left(\frac{n^2}L+\frac{n^3}X\right)\right)\|q/t\|_2^2 .
\end{equation}
In fact, for any subset $S\subseteq I$ we have the finite bound
\[
 \left|\|q/t\|_S^2-\|q/t\|_2^2\right|
 \le \frac{4(n+1)^2}{X}\bigl(|I\setminus S|+2n\bigr)\|q/t\|_2^2 .
\]
\end{lemma}
\begin{proof}
First bound the cost of deleting one point. Put $f(t)=(q(t)/t)^2$. Expand $q$ in $\phi_j$ and
apply Cauchy's inequality. Since
$\sum_{j=0}^n|\phi_j(t)|^2\le\sum_{j=0}^n(2j+1)=(n+1)^2$,
we obtain
$\|q\|_\infty\le(n+1)\|q\|_2\le2(n+1)\|q/t\|_2$.
Thus $0\le f\le M=4(n+1)^2\|q/t\|_2^2$. Each point in the sampled mean
carries weight $1/X$ even after deletions, so removing all missing points costs at most $M|I\setminus S|/X$.

Now compare the full grid with the integral. The grid uses the left endpoint value on each
cell $[i/X,(i+1)/X]$. Choose a point in each cell at which the absolute deviation from that value
is largest. The error on the cell is at most this deviation divided by $X$. To sum the deviations,
draw a vertical interval between the two values of $f$ for each cell. Its length is the deviation.
A horizontal level $y$ strictly inside such an interval must be attained by $f$ at a point $t$ in the
interior of the corresponding cell. That point solves $q(t)^2-yt^2=0$. Unless $f$ is constant, this
equation has at most $2n$ distinct roots, so each level belongs to at most $2n$ of the vertical intervals.
Integrating this count over $[0,M]$ bounds the sum of their lengths by $2nM$. The constant case
has zero grid error. Adding the two costs proves the finite bound and then \eqref{norm}.
\end{proof}

For measured samples one can instead record all pairwise inner products of the basis functions
in a matrix, called the Gram matrix. Choose a basis of $\{q/t:q\in\Pi_n\}$ orthonormal for the integral
on $[1,2]$. Its Gram matrix for that integral is the identity. If every entry of the sampled matrix
differs from its corresponding entry by at most $\delta$, the squared norm of a function with coefficient
vector $a$ changes by at most $\delta(\sum|a_j|)^2\le(n+1)\delta\sum|a_j|^2$. Lemma~\ref{sample} bounds the
change directly, without estimating the entries separately.

\begin{proof}[Proof of Theorem~\ref{optimal}]
\emph{Fixed degree and bounds for all degrees.}
The weights in \eqref{reduce} change each
norm by a factor $1+O(1/P)$, uniformly over polynomials. By the triangle inequality, changing
the target of a fit by at most $\varepsilon$ in norm changes its distance to $\Pi_d$ by at most $\varepsilon$.
Thus \eqref{rms} allows
us to replace $r$ by $g$ at a cost $O(1/L)$ in the sampled distance.

Apply Lemma~\ref{sample} to $q=t(g-p)$, of degree at most $\max(2,d+1)$. For $0\le d\le\log_\rho L$ the
relative squared-norm error is $o(1)$ uniformly, so taking the minimum over $p$ gives
\[
 \sqrt{X\Delta_d}=(1+o(1))\frac L3\left((1+o(1))\eta_d+O(1/L)\right).
\]
If $g=p$ on the interval, the polynomials $8t-2t^2-2$ and $tp(t)$ would agree there and hence
everywhere. Their values at zero differ. Since $\Pi_d$ is finite-dimensional and closed, $\eta_d>0$. This
proves \eqref{fix}. Lemma~\ref{tails} gives $\eta_d\asymp\rho^{-d}$ for every $d\ge1$, proving the lower bound in
\eqref{sandwich} in this
range. Above $\log_\rho L$ that bound is zero on taking $C\ge c$. For all $d\ge1$, the explicit choice in
Proposition~\ref{cheb} and \eqref{rms} give the upper bound.

\emph{Resolving the smaller errors.}
Near the threshold, the $O(1/L)$ cost of ignoring $g_1/L$ can be as
large as the entire fitting error. We now keep this correction and let $d\to\infty$ with $d^5=O(L)$. By
\eqref{continuous} the continuous distance is at least a constant times $d^{-5}/L$. This tells us how accurately
we must preserve distances in returning to the rows.

We use two auxiliary polynomials for different purposes. Since $g_2$ is continuous, choose $s_d\in\Pi_d$
with $\|g_2-s_d\|_\infty=o(1)$. Adding $s_d/L^2$ to a fitted polynomial just changes its coefficients within
$\Pi_d$. For $g_1$ we use its Legendre projection $q_m$ with $m=d^2$. This higher degree serves only to
approximate the target when comparing norms. The controller still has degree at most $d$.

The respective errors from \eqref{rms}, the approximation of $g_2$ and the uniform estimate in Lemma~\ref{tails}
change the sampled distance by at most
\[
 O(L^{-3})+o(L^{-2})+O(d^{-8}/L)=o(d^{-5}/L).
\]
Here $d^5=O(L)$ controls the first two terms. Replacing $g_1$ by $q_m$ costs at most $O(d^{-8}/L)$ in the
continuous distance as well. For every $p\in\Pi_d$, $t(g+q_m/L-p)$ has degree at most $m+1$. Thus $m=d^2$
is also small enough for \eqref{norm}, whose relative error is $O(d^4/L+d^6/X)=o(1)$ independently
of $p$. Taking infima preserves this multiplicative comparison. All additive errors are smaller in
order than the distance itself, so we may multiply
\eqref{continuous} by the factor $L^2/9$ from \eqref{reduce} to obtain
\eqref{law}.
\end{proof}

\begin{proof}[Proof of Corollary~\ref{degrees}]
Write $D_*=\log_\rho L$. The variable in the bounds \eqref{sandwich} is $L\rho^{-d}=\rho^{D_*-d}$. It
stays bounded exactly when $d\ge D_*-O(1)$. This gives \eqref{target}, with degree zero handled by
\eqref{fix}.

To decide when the scaled loss tends to zero we compare with a controller a fixed number of
degrees above the threshold. For each fixed integer $K$, the degree $\lceil D_*\rceil+K$ is in the range of
\eqref{law}. There $X\Delta_d$ has positive lower limit and upper limit
$O(\rho^{-2K})$, with an absolute implied constant.
Since an extra coefficient can always be set to zero, $\Delta_d$ cannot increase with $d$. If $d-D_*\to+\infty$,
comparison with each fixed $K$ and then $K\to\infty$ give $X\Delta_d\to0$. If $d-D_*$ is bounded above on
a subsequence, comparison with a fixed $K$ on that subsequence precludes a vanishing scaled loss.
This proves \eqref{small}.

Take $r$ as in the final assertion. If $d\sim br$ for $b>0$, then
\eqref{law} applies and $L^2r^{10}\rho^{-2d-2}\to0$ since
$\log L=o(r)$ and $\log r=o(r)$. Only the logarithmic endpoint term survives, giving
$Xr^{10}\Delta_d\to16/(9b^{10})$.
An eventual bound $d\ge cr$ gives sufficiency by comparison with $\lfloor cr\rfloor$. Conversely, if $d/r$
has lower limit zero, then for every $b>0$ there is a subsequence on which $d\le\lfloor br\rfloor$. The
upper limit of $Xr^{10}\Delta_d$ is at least $16/(9b^{10})$ for each such $b$, hence infinite. Taking
$r=L^{A/10}$ gives \eqref{power}
and the stated limit. The upper restriction $A\le2$ ensures $r^5=L^{A/2}=O(L)$.
\end{proof}

\section{Numerical examples}
\subsection{The exact price of using a straight line}\label{exact}
In Table~\ref{opening} we fitted a line through the first and last ideal gains. All the error fell on the row for
$16$. Could we do better by allowing a small error on each of the other two rows? Since $P=5$
and $h=0$, the three normalized errors and their energy are
\[
 u=\frac{4-k_6}{6},\qquad v=\frac{5-2k_8}{11},\qquad
 w=\frac{6-2k_9}{11},\qquad E_5(k)=u^2+v^2+w^2.
\]
The zero gain gives $1033/1089$. The line $6-i/3$ gives $25/1089$.

For any straight line the slope between rows $6$ and $8$ equals the slope between $8$ and $9$. The
first gap is twice the second. Hence $(k_8-k_6)/2=k_9-k_8$, or $k_6-3k_8+2k_9=0$. Substituting $k_6=4-6u$,
$k_8=(5-11v)/2$ and $k_9=(6-11w)/2$ gives a single constraint on the errors,
\[
 12u-33v+22w=5.
\]
We seek the point of this plane closest to the origin. Its direction is perpendicular to the plane,
hence parallel to $(12,-33,22)$. Equivalently, Cauchy's inequality gives
\[
 25=(12u-33v+22w)^2\le (12^2+33^2+22^2)E_5(k)=1717E_5(k).
\]
Equality occurs at $(u,v,w)=5(12,-33,22)/1717$. Converting back to gains gives the line $k_i=(10432-654i)/1717$.
It shares the error across all three rows and lowers the energy to $25/1717$.

The quadratic in the introduction expands to $k_i=(5i^2-79i+342)/12$. It passes through
all three points because the slopes over the two gaps can now differ. Thus $\Delta_1(5)=25/1717$ and
$\Delta_2(5)=0$.

\subsection{Larger blocks}
With thousands of rows we can no longer expect a quadratic to pass through all the ideal gains.
How much does its curvature help? Read each line of Table~\ref{numbers} from left to right. After the block
size and the number of pairs come the costs of switching the controller off and of fitting a constant,
a line and a quadratic. The last two columns allow one fitted multiplier of $g$, first alone and then
with the fixed correction $Xj/L^2$.

\begin{table}[!ht]\centering
\caption{Scaled excess $X(E_X-h)$. The final columns fit $cg$ and $cg+Xj/L^2$, respectively. The strict stability threshold applies to $E_X$ itself.}
\label{numbers}
\small\setlength{\tabcolsep}{4.2pt}
\begin{tabular}{@{}rrrrrrrr@{}}\toprule
$X$ & $P$ & Zero gain & $X\Delta_0$ & $X\Delta_1$ & $X\Delta_2$ & Fitted $g$ & Corrected\\\midrule
32 & 158 & 15.47 & 0.127612 & 0.030929 & 0.026042 & 0.025400 & 0.055636\\
64 & 483 & 21.01 & 0.127357 & 0.025374 & 0.013167 & 0.019318 & 0.021111\\
256 & 5134 & 36.99 & 0.188369 & 0.021531 & 0.009675 & 0.019690 & 0.010993\\
1024 & 57134 & 58.50 & 0.317562 & 0.023929 & 0.003714 & 0.014224 & 0.004098\\
4096 & 658066 & 85.82 & 0.478607 & 0.029583 & 0.002865 & 0.014459 & 0.002647\\
16384 & 7884410 & 119.02 & 0.678350 & 0.034635 & 0.001679 & 0.013552 & 0.000951\\
65536 & 97659399 & 158.04 & 0.923137 & 0.043114 & 0.001412 & 0.013676 & 0.000436\\
262144 & 1244504396 & 202.91 & 1.211442 & 0.052791 & 0.001444 & 0.013670 & 0.000186\\
\bottomrule\end{tabular}
\end{table}

All eight blocks have $h=0$. To recover the multiplier of the feedback loop, divide a reported
cost by $X$. For instance, the entry $1.211442$ for the constant fit in the last row gives an energy of
about $4.62\times10^{-6}$, well below one. The slight rise in $X\Delta_2$ between the last two rows is consistent
with \eqref{fix}. With the degree fixed, even a small positive $\eta_d^2$ is eventually multiplied by a growing
factor $L^2/9$.

\begin{figure}[!t]\centering
\setlength{\unitlength}{1pt}
\begin{picture}(430,157)
\color{linecol}\linethickness{0.35pt}
\put(32.00,31.60){\line(1,0){370}}\put(24.60,31.60){\makebox(0,0)[r]{\color{blue}\footnotesize $2.4$}}
\put(32.00,58.80){\line(1,0){370}}\put(24.60,58.80){\makebox(0,0)[r]{\color{blue}\footnotesize $2.8$}}
\put(32.00,86.00){\line(1,0){370}}\put(24.60,86.00){\makebox(0,0)[r]{\color{blue}\footnotesize $3.2$}}
\put(32.00,113.20){\line(1,0){370}}\put(24.60,113.20){\makebox(0,0)[r]{\color{blue}\footnotesize $3.6$}}
\put(32.00,140.40){\line(1,0){370}}\put(24.60,140.40){\makebox(0,0)[r]{\color{blue}\footnotesize $4$}}
\put(32.00,18.00){\line(0,1){129}}\put(32.00,7.80){\makebox(0,0){\color{blue}\footnotesize $1$}}
\put(124.50,18.00){\line(0,1){129}}\put(124.50,7.80){\makebox(0,0){\color{blue}\footnotesize $1.25$}}
\put(217.00,18.00){\line(0,1){129}}\put(217.00,7.80){\makebox(0,0){\color{blue}\footnotesize $1.5$}}
\put(309.50,18.00){\line(0,1){129}}\put(309.50,7.80){\makebox(0,0){\color{blue}\footnotesize $1.75$}}
\put(402.00,18.00){\line(0,1){129}}\put(402.00,7.80){\makebox(0,0){\color{blue}\footnotesize $2$}}
\put(421,8){\makebox(0,0){$t$}}\color{blue!48}
\put(32.00,83.18){\circle*{2.25}}
\put(34.89,77.69){\circle*{2.25}}
\put(36.34,81.98){\circle*{2.25}}
\put(37.78,75.48){\circle*{2.25}}
\put(39.23,79.34){\circle*{2.25}}
\put(40.67,78.23){\circle*{2.25}}
\put(43.56,78.32){\circle*{2.25}}
\put(45.01,81.45){\circle*{2.25}}
\put(46.45,76.69){\circle*{2.25}}
\put(47.90,78.63){\circle*{2.25}}
\put(49.34,82.66){\circle*{2.25}}
\put(52.23,80.01){\circle*{2.25}}
\put(55.12,77.10){\circle*{2.25}}
\put(56.57,78.83){\circle*{2.25}}
\put(58.02,81.17){\circle*{2.25}}
\put(59.46,76.24){\circle*{2.25}}
\put(60.91,79.73){\circle*{2.25}}
\put(63.80,76.35){\circle*{2.25}}
\put(65.24,79.16){\circle*{2.25}}
\put(66.69,82.71){\circle*{2.25}}
\put(69.58,80.13){\circle*{2.25}}
\put(72.47,77.22){\circle*{2.25}}
\put(73.91,79.84){\circle*{2.25}}
\put(75.36,83.18){\circle*{2.25}}
\put(76.80,77.65){\circle*{2.25}}
\put(78.25,78.97){\circle*{2.25}}
\put(79.70,82.47){\circle*{2.25}}
\put(81.14,76.78){\circle*{2.25}}
\put(82.59,80.92){\circle*{2.25}}
\put(84.03,80.99){\circle*{2.25}}
\put(86.92,80.10){\circle*{2.25}}
\put(88.37,80.13){\circle*{2.25}}
\put(89.81,77.95){\circle*{2.25}}
\put(91.26,79.25){\circle*{2.25}}
\put(92.70,83.20){\circle*{2.25}}
\put(94.15,76.18){\circle*{2.25}}
\put(95.59,80.04){\circle*{2.25}}
\put(97.04,83.94){\circle*{2.25}}
\put(98.48,75.56){\circle*{2.25}}
\put(99.93,78.87){\circle*{2.25}}
\put(101.38,80.96){\circle*{2.25}}
\put(102.82,76.60){\circle*{2.25}}
\put(104.27,79.26){\circle*{2.25}}
\put(107.16,75.62){\circle*{2.25}}
\put(108.60,77.90){\circle*{2.25}}
\put(110.05,79.19){\circle*{2.25}}
\put(112.94,77.79){\circle*{2.25}}
\put(115.83,75.72){\circle*{2.25}}
\put(117.27,79.32){\circle*{2.25}}
\put(118.72,80.94){\circle*{2.25}}
\put(121.61,77.29){\circle*{2.25}}
\put(123.05,79.03){\circle*{2.25}}
\put(124.50,76.90){\circle*{2.25}}
\put(125.95,78.74){\circle*{2.25}}
\put(127.39,77.73){\circle*{2.25}}
\put(128.84,73.51){\circle*{2.25}}
\put(130.28,75.98){\circle*{2.25}}
\put(131.73,78.40){\circle*{2.25}}
\put(133.17,75.89){\circle*{2.25}}
\put(134.62,76.29){\circle*{2.25}}
\put(136.06,78.24){\circle*{2.25}}
\put(137.51,74.07){\circle*{2.25}}
\put(138.95,76.69){\circle*{2.25}}
\put(141.84,69.64){\circle*{2.25}}
\put(143.29,75.80){\circle*{2.25}}
\put(144.73,76.22){\circle*{2.25}}
\put(146.18,74.33){\circle*{2.25}}
\put(147.62,77.24){\circle*{2.25}}
\put(150.52,72.19){\circle*{2.25}}
\put(151.96,74.72){\circle*{2.25}}
\put(153.41,77.49){\circle*{2.25}}
\put(154.85,72.77){\circle*{2.25}}
\put(156.30,74.81){\circle*{2.25}}
\put(157.74,77.83){\circle*{2.25}}
\put(159.19,70.28){\circle*{2.25}}
\put(160.63,75.22){\circle*{2.25}}
\put(162.08,77.56){\circle*{2.25}}
\put(164.97,74.17){\circle*{2.25}}
\put(167.86,72.10){\circle*{2.25}}
\put(169.30,75.28){\circle*{2.25}}
\put(170.75,73.79){\circle*{2.25}}
\put(173.64,73.57){\circle*{2.25}}
\put(175.09,77.28){\circle*{2.25}}
\put(176.53,70.80){\circle*{2.25}}
\put(177.98,73.26){\circle*{2.25}}
\put(179.42,78.08){\circle*{2.25}}
\put(182.31,73.86){\circle*{2.25}}
\put(183.76,75.24){\circle*{2.25}}
\put(185.20,67.64){\circle*{2.25}}
\put(186.65,74.42){\circle*{2.25}}
\put(188.09,75.89){\circle*{2.25}}
\put(189.54,69.00){\circle*{2.25}}
\put(190.98,72.95){\circle*{2.25}}
\put(193.88,71.43){\circle*{2.25}}
\put(195.32,71.97){\circle*{2.25}}
\put(196.77,73.96){\circle*{2.25}}
\put(198.21,70.35){\circle*{2.25}}
\put(199.66,69.00){\circle*{2.25}}
\put(202.55,69.03){\circle*{2.25}}
\put(203.99,72.01){\circle*{2.25}}
\put(205.44,72.40){\circle*{2.25}}
\put(206.88,70.02){\circle*{2.25}}
\put(208.33,69.77){\circle*{2.25}}
\put(211.22,69.07){\circle*{2.25}}
\put(212.66,67.59){\circle*{2.25}}
\put(214.11,66.73){\circle*{2.25}}
\put(217.00,70.48){\circle*{2.25}}
\put(218.45,71.27){\circle*{2.25}}
\put(219.89,67.00){\circle*{2.25}}
\put(221.34,67.15){\circle*{2.25}}
\put(222.78,66.14){\circle*{2.25}}
\put(225.67,67.08){\circle*{2.25}}
\put(227.12,71.14){\circle*{2.25}}
\put(228.56,67.08){\circle*{2.25}}
\put(230.01,67.05){\circle*{2.25}}
\put(231.45,66.36){\circle*{2.25}}
\put(232.90,63.63){\circle*{2.25}}
\put(234.34,68.46){\circle*{2.25}}
\put(237.23,69.04){\circle*{2.25}}
\put(238.68,68.41){\circle*{2.25}}
\put(240.12,63.39){\circle*{2.25}}
\put(243.02,65.18){\circle*{2.25}}
\put(244.46,71.02){\circle*{2.25}}
\put(245.91,64.62){\circle*{2.25}}
\put(247.35,66.30){\circle*{2.25}}
\put(248.80,67.66){\circle*{2.25}}
\put(250.24,59.96){\circle*{2.25}}
\put(251.69,64.34){\circle*{2.25}}
\put(254.58,65.55){\circle*{2.25}}
\put(256.02,64.71){\circle*{2.25}}
\put(257.47,61.26){\circle*{2.25}}
\put(258.91,59.25){\circle*{2.25}}
\put(260.36,60.36){\circle*{2.25}}
\put(261.80,61.09){\circle*{2.25}}
\put(263.25,56.53){\circle*{2.25}}
\put(264.70,61.31){\circle*{2.25}}
\put(266.14,64.55){\circle*{2.25}}
\put(269.03,62.22){\circle*{2.25}}
\put(271.92,54.34){\circle*{2.25}}
\put(273.37,60.16){\circle*{2.25}}
\put(274.81,62.34){\circle*{2.25}}
\put(276.26,59.65){\circle*{2.25}}
\put(277.70,61.69){\circle*{2.25}}
\put(279.15,66.29){\circle*{2.25}}
\put(280.59,53.21){\circle*{2.25}}
\put(282.04,59.84){\circle*{2.25}}
\put(283.48,57.26){\circle*{2.25}}
\put(286.38,56.31){\circle*{2.25}}
\put(289.27,52.94){\circle*{2.25}}
\put(290.71,55.91){\circle*{2.25}}
\put(292.16,61.93){\circle*{2.25}}
\put(293.60,55.15){\circle*{2.25}}
\put(295.05,57.06){\circle*{2.25}}
\put(297.94,52.34){\circle*{2.25}}
\put(299.38,56.14){\circle*{2.25}}
\put(300.83,54.83){\circle*{2.25}}
\put(303.72,57.21){\circle*{2.25}}
\put(305.16,48.80){\circle*{2.25}}
\put(306.61,51.04){\circle*{2.25}}
\put(308.05,51.35){\circle*{2.25}}
\put(309.50,55.76){\circle*{2.25}}
\put(312.39,53.13){\circle*{2.25}}
\put(313.84,55.86){\circle*{2.25}}
\put(315.28,52.26){\circle*{2.25}}
\put(316.73,52.86){\circle*{2.25}}
\put(318.17,62.34){\circle*{2.25}}
\put(319.62,52.04){\circle*{2.25}}
\put(321.06,51.47){\circle*{2.25}}
\put(323.95,47.44){\circle*{2.25}}
\put(325.40,49.70){\circle*{2.25}}
\put(326.84,57.06){\circle*{2.25}}
\put(329.73,50.07){\circle*{2.25}}
\put(332.62,43.60){\circle*{2.25}}
\put(334.07,54.40){\circle*{2.25}}
\put(335.52,47.49){\circle*{2.25}}
\put(338.41,47.85){\circle*{2.25}}
\put(339.85,50.55){\circle*{2.25}}
\put(341.30,45.09){\circle*{2.25}}
\put(342.74,49.83){\circle*{2.25}}
\put(344.19,52.93){\circle*{2.25}}
\put(345.63,47.21){\circle*{2.25}}
\put(347.08,42.25){\circle*{2.25}}
\put(348.52,46.45){\circle*{2.25}}
\put(349.97,47.33){\circle*{2.25}}
\put(351.41,46.51){\circle*{2.25}}
\put(352.86,46.55){\circle*{2.25}}
\put(355.75,43.52){\circle*{2.25}}
\put(357.20,50.77){\circle*{2.25}}
\put(358.64,37.62){\circle*{2.25}}
\put(360.09,47.97){\circle*{2.25}}
\put(361.53,49.14){\circle*{2.25}}
\put(362.98,38.01){\circle*{2.25}}
\put(364.42,45.34){\circle*{2.25}}
\put(367.31,35.54){\circle*{2.25}}
\put(368.76,42.25){\circle*{2.25}}
\put(370.20,45.49){\circle*{2.25}}
\put(373.09,37.11){\circle*{2.25}}
\put(374.54,45.37){\circle*{2.25}}
\put(375.98,33.05){\circle*{2.25}}
\put(377.43,40.73){\circle*{2.25}}
\put(378.88,50.82){\circle*{2.25}}
\put(380.32,26.00){\circle*{2.25}}
\put(381.77,40.46){\circle*{2.25}}
\put(384.66,32.05){\circle*{2.25}}
\put(386.10,44.01){\circle*{2.25}}
\put(387.55,38.44){\circle*{2.25}}
\put(390.44,37.09){\circle*{2.25}}
\put(391.88,44.74){\circle*{2.25}}
\put(393.33,33.37){\circle*{2.25}}
\put(394.77,32.65){\circle*{2.25}}
\put(396.22,29.20){\circle*{2.25}}
\put(399.11,35.74){\circle*{2.25}}
\put(400.55,38.44){\circle*{2.25}}
\color{blue}\linethickness{1.3pt}\polyline%
  (32.00,140.40)(38.17,140.36)(44.33,140.25)(50.50,140.08)(56.67,139.83)(62.83,139.53)%
  (69.00,139.16)(75.17,138.74)(81.33,138.27)(87.50,137.74)(93.67,137.16)(99.83,136.54)%
  (106.00,135.87)(112.17,135.15)(118.33,134.40)(124.50,133.60)(130.67,132.76)(136.83,131.89)%
  (143.00,130.98)(149.17,130.04)(155.33,129.07)(161.50,128.06)(167.67,127.02)(173.83,125.95)%
  (180.00,124.86)(186.17,123.73)(192.33,122.58)(198.50,121.41)(204.67,120.21)(210.83,118.98)%
  (217.00,117.73)(223.17,116.46)(229.33,115.17)(235.50,113.86)(241.67,112.52)(247.83,111.17)%
  (254.00,109.80)(260.17,108.41)(266.33,107.00)(272.50,105.58)(278.67,104.13)(284.83,102.67)%
  (291.00,101.20)(297.17,99.71)(303.33,98.21)(309.50,96.69)(315.67,95.15)(321.83,93.60)%
  (328.00,92.04)(334.17,90.47)(340.33,88.88)(346.50,87.29)(352.67,85.68)(358.83,84.05)%
  (365.00,82.42)(371.17,80.78)(377.33,79.12)(383.50,77.46)(389.67,75.78)(395.83,74.10)%
  (402.00,72.40)
\color{warm}\linethickness{1.3pt}\polyline%
  (32.00,79.60)(38.17,80.26)(44.33,80.81)(50.50,81.27)(56.67,81.65)(62.83,81.95)%
  (69.00,82.18)(75.17,82.34)(81.33,82.43)(87.50,82.47)(93.67,82.45)(99.83,82.38)%
  (106.00,82.25)(112.17,82.08)(118.33,81.86)(124.50,81.59)(130.67,81.29)(136.83,80.94)%
  (143.00,80.55)(149.17,80.12)(155.33,79.65)(161.50,79.15)(167.67,78.62)(173.83,78.05)%
  (180.00,77.45)(186.17,76.82)(192.33,76.16)(198.50,75.46)(204.67,74.74)(210.83,73.99)%
  (217.00,73.22)(223.17,72.41)(229.33,71.59)(235.50,70.73)(241.67,69.85)(247.83,68.95)%
  (254.00,68.02)(260.17,67.07)(266.33,66.09)(272.50,65.09)(278.67,64.07)(284.83,63.03)%
  (291.00,61.97)(297.17,60.88)(303.33,59.77)(309.50,58.64)(315.67,57.49)(321.83,56.32)%
  (328.00,55.13)(334.17,53.91)(340.33,52.68)(346.50,51.42)(352.67,50.14)(358.83,48.84)%
  (365.00,47.52)(371.17,46.17)(377.33,44.80)(383.50,43.41)(389.67,41.99)(395.83,40.54)%
  (402.00,39.06)
\color{sea}\linethickness{1.3pt}\polyline%
  (32.00,79.83)(38.17,79.84)(44.33,79.83)(50.50,79.79)(56.67,79.73)(62.83,79.63)%
  (69.00,79.52)(75.17,79.37)(81.33,79.20)(87.50,79.00)(93.67,78.78)(99.83,78.53)%
  (106.00,78.25)(112.17,77.95)(118.33,77.62)(124.50,77.26)(130.67,76.88)(136.83,76.47)%
  (143.00,76.03)(149.17,75.57)(155.33,75.08)(161.50,74.56)(167.67,74.02)(173.83,73.45)%
  (180.00,72.86)(186.17,72.24)(192.33,71.59)(198.50,70.91)(204.67,70.21)(210.83,69.48)%
  (217.00,68.73)(223.17,67.95)(229.33,67.14)(235.50,66.31)(241.67,65.45)(247.83,64.56)%
  (254.00,63.65)(260.17,62.71)(266.33,61.74)(272.50,60.75)(278.67,59.73)(284.83,58.69)%
  (291.00,57.61)(297.17,56.52)(303.33,55.39)(309.50,54.24)(315.67,53.06)(321.83,51.86)%
  (328.00,50.62)(334.17,49.37)(340.33,48.08)(346.50,46.77)(352.67,45.44)(358.83,44.07)%
  (365.00,42.68)(371.17,41.27)(377.33,39.82)(383.50,38.35)(389.67,36.86)(395.83,35.34)%
  (402.00,33.79)
\end{picture}
\caption{At $X=256$ each point shows $r_i$ on a represented row. The \textcolor{blue}{upper curve} is $g$, the \textcolor{warm}{orange curve} is $g+g_1/L$ and the \textcolor{sea}{green curve} is the quadratic fit in the scaled coordinates of \eqref{reduce}. The first correction explains much of the displacement from $g$.}
\label{plot}
\end{figure}
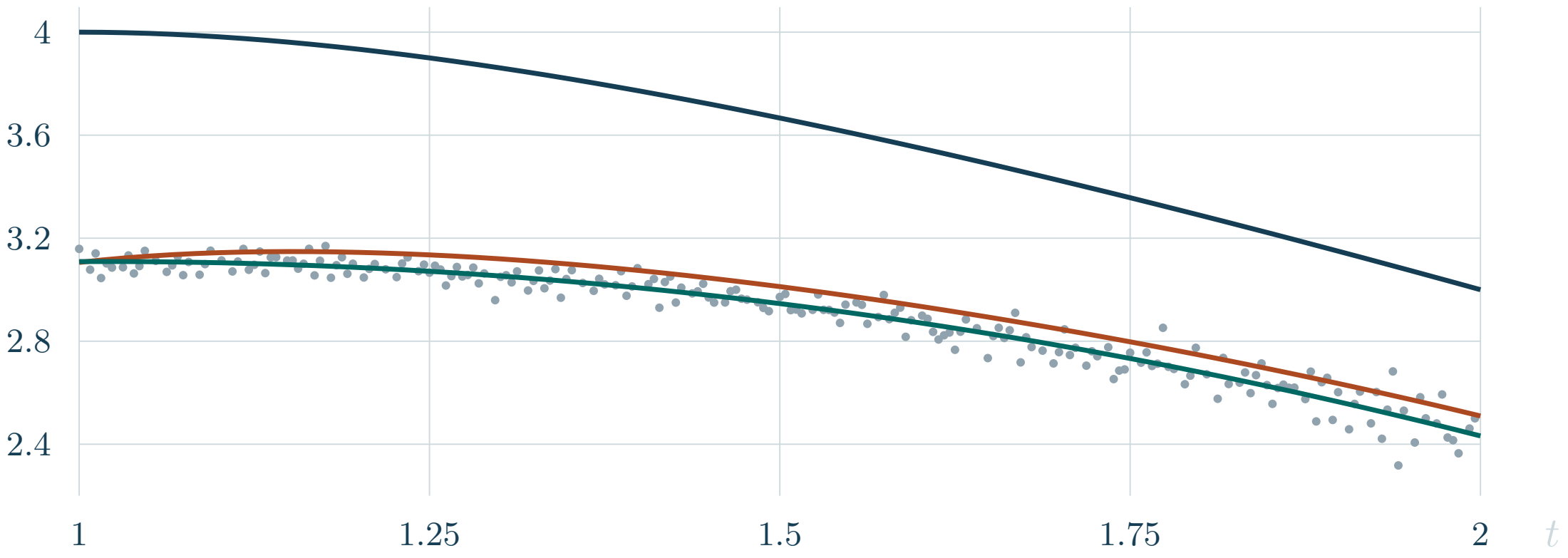

Figure~\ref{plot} shows what the quadratic has to accomplish. Each dot is the scaled gain that would
cancel one row. The leading curve captures the overall fall from left to right but sits above
the observations. The first correction accounts for much of the vertical separation. The fitted
quadratic follows the centre of the observations, leaving the small row-to-row fluctuations in the
residual.

\paragraph{Reproducing the counts.}
The largest block contains more than a billion pairs. We can count
them without storing a list of that length. Index odd numbers by writing $p=2m+1$ and $q=2n+1$.
Then $p+q=2i$ is equivalent to $m+n=i-1$. Let $A_m$ be one if $2m+1$ is prime and $0\le m<2X$,
and zero otherwise. For two sequences the convolution $(A*B)_j=\sum_m A_mB_{j-m}$
collects products whose indices add to $j$. Each pair occurs in both orders, so
\[
 2a_i=(A*A)_{i-1}\qquad(i\in J).
\]

To count connections, let $M_j$ be one when $j+1\in J$ and zero otherwise. Then $d_m^*=A_m\sum_n A_n M_{m+n}$
counts the retained rows containing $2m+1$ when it is prime. For each prime
we subtract its occurrence in the current row and sum over all its possible partners there. By
\eqref{degreeid} this gives
\[
 B_i=\big((d^*-A)*A\big)_{i-1}.
\]
Each orientation now contributes the connections of its first prime, so the two orientations together
account for both summands.

The numerical scripts evaluate the convolutions by the fast Fourier transform and check the
integer counts with two independent modular transforms. They fit the gains in a Chebyshev basis.
This changes the coordinates of the coefficients while leaving the polynomial space unchanged.
The \href{https://luchesart.github.io/How-Complex-Must-a-Polynomial-Controller-Be/\#/lab}{numerical lab}
enumerates the pairs directly for smaller blocks. To see the cost of
an empty row, remove all pairs from one row and recompute the overlaps. This is a deliberate
change to the data, useful for testing the feedback model.

\paragraph{A separate check of the approximation tails.}
We can test the constants of Lemma~\ref{tails}
without counting a single prime. Truncating at degree $384$, put
\[
 U_d=\sum_{d<n\le384}u_n^2,\quad V_d=\sum_{d<n\le384}v_n^2,\quad
 W_d=\sum_{d<n\le384}|u_nv_n|.
\]
We use Gauss--Legendre quadrature for $J_n$ and for the coefficients of $g_1$. From $g_1$ we first subtract
the line joining its endpoint values. Orthogonality to every line leaves all coefficients of degree at
least two unchanged. The first two ratios compare the numerical tails with their predicted sizes.
The third compares the absolute mixed sum with their geometric mean.
\begin{center}\small
\begin{tabular}{@{}rrrr@{}}\toprule
$d$ & $U_d/(\pi\rho^{-2d-2})$ & $V_d/(16d^{-10})$ & $W_d/\sqrt{U_dV_d}$\\\midrule
8 & 0.9727 & 0.2661 & 0.6815\\
32 & 0.9921 & 0.6597 & 0.3544\\
64 & 0.9960 & 0.8078 & 0.2593\\
128 & 0.9980 & 0.8976 & 0.1874\\\bottomrule
\end{tabular}
\end{center}
The geometric term is already close to its prediction at $d=8$. The logarithmic term approaches
its limit more slowly. The decreasing last column illustrates the separation of the two effects.
Doubling the quadrature order from $1024$ changes each ratio by less than $10^{-4}$. This check leaves
out the terms beyond $384$ in both runs.

\section{Potential applications}\label{sec:applications}

The same sum of squares answers two different questions. As a statistic of the prime pairs, it
contains an integer we would like to recover. As a property of the feedback loop, it tells us how
much of a signal can survive one step. We use both interpretations below. The pump example
then shows how the polynomial construction can be used in a separate control problem.
Finally we return to the prime pairs and change a single input in the diagram to see
which feature of the arithmetic determines the degree.

\subsection{Number theory and the Goldbach exceptional set}
A row with many representations has many opportunities to share primes with other rows. To
compare rows of different sizes, count the shared primes per representation, $B_i/a_i$. To compare
blocks of different lengths, multiply this ratio by $L/X$ and compare rows at the same relative
position $t_i$. The leading profile decreases from $g(1)=4$ to $g(2)=3$. Thus the predicted overlap
per pair is greater for targets near the beginning of a large block than for targets near its end.

This comparison requires $a_i>0$. What happens to the rows on which the ratio is undefined?
Each contributes exactly one to the energy. If the represented rows together contribute less than
one, we can recover the number of unrepresented targets by discarding the fractional part of the
total energy.

\begin{corollary}[Counting exceptional rows]\label{app-count}
For each fixed $A>0$ and all sufficiently large $X$,
there is a set $G\subseteq S$ with $|J\setminus G|\le X/L^A$ such that, uniformly for $i\in G$,
\[
 \frac L X\frac{B_i}{a_i}=g(t_i)+\frac{g_1(t_i)}{L}+O_A(L^{-2}).
\]
On any finite block, $E_X(k)-h<1$ implies $h=\lfloor E_X(k)\rfloor$. In particular, for all sufficiently large
$X$ the explicit gain $k_i=(X/L)g(t_i)$ gives
\begin{equation}\label{floor-law}
                   h=\big\lfloor E_X\big((X/L)g\big)\big\rfloor .
\end{equation}
If $E_X(k)<1$ for some gain $k$, every target in that block is a sum of two primes.
\end{corollary}
\begin{proof}\label{pf-count}
Use \eqref{good} with exponent $B=\max(A,3)+1$. This leaves at most $C_B X/L^B$ rows outside $G$,
which is at most $X/L^A$ once $L^{B-A}\ge C_B$. On $G$ the error after scaling is $(L/X)O_B(X/L^B)=O_B(L^{1-B})$.
Substituting \eqref{expand} now gives the stated accuracy because $g_2$ is bounded on $[1,2]$ by
continuity.

For the integer count, Proposition~\ref{stable} gives
\[
 E_X(k)=h+\sum_{i\in S} z_i(k)^2.
\]
The hypothesis places this sum of squares in $[0,1)$, hence the total in $[h,h+1)$. For the explicit
gain the sum is $O(1/X)$ by \eqref{fine} and eventually falls below one. Finally, $E_X(k)<1$ forces $h=0$.
The omitted prime midpoints already have the representation $2p=p+p$.
\end{proof}
A represented row can lie outside $G$ simply because its overlap is unusual. Only empty rows
contribute to $h$. The gain in \eqref{floor-law} can be chosen before counting pairs, but deciding whether $h=0$
still requires information about the \emph{total} energy. For summands in prescribed residue classes one
would first need to identify the admissible targets and derive the corresponding pair count and
overlap profile.

\subsection{Control theory and the precision of a gain law}
Suppose we want at most a fraction $\gamma$ of the signal to return at each step. Once we have chosen
the degree, how accurately must we store the coefficients? Changing one coefficient generally
changes many gains. For example, if the scaled polynomial $p(t)=c_0+c_1t$ acquires a slope error $\delta$,
the gain changes by $(X/L)t_i\delta$. We can evaluate the combined effect of all the rounding errors
by computing the change $\delta k_i$ in each row. Equation~\eqref{energy} then gives the change in its normalized
error as $-b_i\delta k_i$.

\begin{corollary}[Coefficient precision]\label{app-round}
The family $(X/L)\Pi_d$ contains a gain of energy at most $\gamma$
exactly when $h+\Delta_d(X)\le\gamma$. Let $k_*$ be any minimizer and $k_*+\delta k$ a rounded gain in this
family. With $b_i=a_i/(1+Pa_i)$,
\[
 E_X(k_*+\delta k)=E_X(k_*)+W,\qquad W=\sum_{i\in S} b_i^2\,\delta k_i^2.
\]
The rounded gain meets the target exactly when $W\le\gamma-E_X(k_*)$.
\end{corollary}
\begin{proof}\label{pf-round}
Proposition~\ref{fit} gives a minimizer of energy $h+\Delta_d(X)$. Expanding the squares after rounding
gives
\[
 E_X(k_*+\delta k)-E_X(k_*)=
 -2\sum_{i\in S} z_i(k_*) b_i\delta k_i+W .
\]
The difference of two admissible polynomials is again admissible. Hence $b\,\delta k$ is a direction along
which we could have adjusted the original fit. At the minimum the residual is orthogonal to every
such direction by Proposition~\ref{fit}, so the first sum vanishes. Subtracting the minimum from $\gamma$ gives
the criterion.
\end{proof}

For the block in Section~\ref{exact}, round the intercept and slope of $(10432-654i)/1717$ to one
decimal place in the variable $i$. The line $6.1-0.4i$ gives gains $3.7,2.9,2.5$ and energy
\[
 (1/20)^2+(-4/55)^2+(1/11)^2=777/48400\simeq 0.01605 .
\]
This meets a target of $0.02$. How much additional error in the state update could we tolerate?

Write $R$ for the difference between the implemented update matrix and the matrix in
Figure~\ref{control-diagram}.
The induced Euclidean norm $\|R\|_2=\max_{\|x\|_2=1}\|Rx\|_2$ measures the largest error in the next state
per unit length of the current state.

\begin{corollary}[Contraction under a matrix perturbation]\label{app-robust}
Let $A(k)=z(k)z(k)^{\mathsf T}$ in Figure~\ref{control-diagram}. In
the induced Euclidean norm,
\[
  \|A(k)\|_2=E_X(k),\qquad \|A(k)+R\|_2\le E_X(k)+\varepsilon
  \quad\text{if }\|R\|_2\le\varepsilon .
\]
Thus a degree bound $d$ permits $\|A(k)\|_2\le\gamma$ exactly when $h+\Delta_d(X)\le\gamma$. If
$E_X(k)+\varepsilon<1$,
the perturbed update strictly decreases the norm of every nonzero state. For the rounded gain of
Corollary~\ref{app-round}, the upper bound becomes $E_X(k_*)+W+\varepsilon$.
\end{corollary}
\begin{proof}\label{pf-robust}
The readout $z^{\mathsf T}x$ has magnitude at most $\|z\|_2\|x\|_2$ by Cauchy--Schwarz. The state update
multiplies it by $z$, introducing a second factor $\|z\|_2$. Equality holds for $x=z$ when $z\ne0$.
For $z=0$ the update is zero. Thus $\|A(k)\|_2=\|z\|_2^2=E_X(k)$. The triangle inequality gives
$\|(A(k)+R)x\|_2\le (E_X(k)+\varepsilon)\|x\|_2$.
Apply Corollary~\ref{app-round} to obtain the degree and rounding
claims.
\end{proof}
In the rounded example, a bound $\|R\|_2\le 0.003$ still guarantees a factor below $0.02$. The
rounding cost $W$ is exact, whereas the perturbation bound allows the two contributions to reinforce
one another. A plant with additional dynamics requires an independent justification for the
bound on $R$.

\subsection{Practical control of a pump with variable effectiveness}
Consider a tank at a steady operating point where inflow balances outflow. Let $x_n$ be the actual
volume minus the desired volume at sample $n$ and $u_n$ the signed change from the steady pump
command over the next sampling interval. Suppose that a unit change in command changes the
volume by $\theta_n$ units over that interval. Choose units so that the minimum effectiveness is one
and assume the maximum is at most twice the minimum. In a delay-free model we then have $1\le\theta_n\le2$
and
\[
 x_{n+1}=x_n+\theta_n u_n,\qquad u_n=-k(\hat\theta_n)x_n .
\]
The controller uses the measured effectiveness $\hat\theta_n$ to select its gain at each sample. This is gain
scheduling~\cite{rugh}.

With an exact measurement $t=\theta_n$, the next error is $(1-tk(t))x_n$. Choosing $k(t)=1/t$
cancels it in one step. Suppose we want to implement the gain by a multiplication and an
addition, $k(t)=a+bt$. The largest fraction of the error that can survive is then the largest value
of $|1-tk(t)|$ on $[1,2]$. This is precisely the weighted reciprocal approximation of Proposition~\ref{cheb},
since
$|1-tk(t)|=t|1/t-k(t)|$.

\begin{corollary}[Affine pump control]\label{app-pump}
Among all affine gains, the unique minimizer of $\max_{1\le t\le2}|1-tk(t)|$
is
\[
 k(t)=\frac{24-8t}{17},\qquad
 1-tk(t)=\frac{T_2(3-2t)}{17}.
\]
For exact measurements, $|x_{n+1}|\le |x_n|/17$ and $|x_n|\le 17^{-n}|x_0|$ for every sequence of operating
points. More generally, if $\hat\theta_n\in[1,2]$ and $|\theta_n-\hat\theta_n|\le\varepsilon$ at each sample,
then
\[
 |x_{n+1}|\le q|x_n|,\qquad |x_n|\le q^n|x_0|,\qquad q=\frac{1+16\varepsilon}{17}.
\]
In particular, $\varepsilon<1$ guarantees strict contraction for nonzero errors.
\end{corollary}
\begin{proof}\label{pf-pump}
For any affine gain, the residual $r(t)=1-t(a+bt)$ is a polynomial of degree at most
two with $r(0)=1$. The change of variable $3-2t$ takes $[1,2]$ onto $[-1,1]$. Since $T_2(s)=2s^2-1$
stays between $-1$ and $1$ there, we try $T_2(3-2t)$ and divide by $T_2(3)=17$ to enforce $r(0)=1$.
Expanding gives the stated gain.

To see why no line does better, interpolate $r$ at $1,3/2,2$ and evaluate the interpolating polynomial
at zero. This gives
\[
                6r(1)-8r(3/2)+3r(2)=1 .
\]
Consequently the largest of the three absolute residuals is at least $1/(6+8+3)=1/17$. Equality
requires the residuals to be $1/17,-1/17,1/17$, respectively, fixing $a=24/17$ and $b=-8/17$.

For a measured value $m=\hat\theta_n$, the gain decreases from $16/17$ to $8/17$ as $m$ runs from one to
two. Split the multiplier into the residual at the measured value and the effect of the measurement
error. Then
\[
 |1-\theta_n k(m)|\le |1-m k(m)|+|\theta_n-m|\,|k(m)|
 \le \frac1{17}+\varepsilon\frac{16}{17}=q.
\]
The same bound holds at every step even when the effectiveness changes. Multiplying by $|x_n|$
and iterating gives both trajectory estimates, with $\varepsilon=0$ for exact measurements.
\end{proof}
At $t=3/2$, an excess of $17$ volume units becomes a deficit of one unit after a single step.
The sign can change even as the magnitude shrinks. With measurement error at most $0.05$, the
bound on the
remaining fraction increases from $1/17$ to $9/85$, about $10.6\%$.

A calibration test would estimate the effectiveness from small command increments and check
the estimate at pump settings withheld from the fit. A tank trial would also have to establish
when delay and command saturation can be neglected. The pump calculation uses the reciprocal
relation in the tank model. The double-logarithmic degree law in Corollary~\ref{degrees} depends on the
arithmetic overlap profile.

\subsection{How the choice of comparison rows changes the controller}\label{sec:past}

Suppose we are given the same table of prime pairs twice. On the first copy we mark
every other retained row in the block that uses a given summand. On the second copy
we ask where that summand has occurred \emph{before} the row in question. To answer
the second question we can look back beyond the beginning of the table. The rows to
which we apply gains stay exactly the same. How much can this change the degree of
the controller?

\paragraph{Two counts for the same row.}
For any $j\ge3$ let $\mathcal S(j)=\{p\in\PP:2j-p\in\PP\}$. This set includes $j$
itself when $j$ is prime. For $i\in J$ we have $\mathcal S(i)=P_i$. Compare
\begin{equation}\label{two-counts}
 B_i=\sum_{j\in J\setminus\{i\}}|\mathcal S(i)\cap\mathcal S(j)|,
 \qquad
 T(i)=\sum_{3\le j<i}|\mathcal S(i)\cap\mathcal S(j)|.
\end{equation}
The second sum is Bilokon's one-sided row mass~\cite[(8)]{bilokon}.
It includes earlier rows with prime midpoints. Here \emph{earlier} refers to the order
of the even integers, independently of the time step $n$ in Figure~\ref{control-diagram}.

Return to $16=3+13=5+11$ in Table~\ref{opening}. The
\href{https://luchesart.github.io/How-Complex-Must-a-Polynomial-Controller-Be/\#/compare/5/8}{interactive comparison}
shows which rows enter each count. The middle line below lists the primes
each row shares with $\{3,5,11,13\}$.
\begin{center}
\begin{tabular}{@{}lcccccc@{}}\toprule
Other target $2j$ & $6$ & $8$ & $10$ & $12$ & $14$ & $18$\\
Shared primes & $3$ & $3,5$ & $3,5$ & $5$ & $3,11$ & $5,11,13$\\
Size & $1$ & $2$ & $2$ & $1$ & $2$ & $3$\\\bottomrule
\end{tabular}
\end{center}
The two retained neighbours give $B_8=1+3=4$. The five earlier rows give
$T(8)=1+2+2+1+2=8$. We still have two pairs through which to act. To cancel the
row exactly we must now subtract $(1+8)/2=9/2$ per pair in place of $(1+4)/2=5/2$.

\paragraph{What is held fixed?}
In the upper branch of Figure~\ref{control-diagram} replace $1+B_i$ by $1+T(i)$.
Keep $J$, its represented subset $S$, the total $P$, the polynomial gain and
the denominator $1+Pa_i$. In particular, we do not include extra pairs in $P$
when we look back beyond the block. The new least excess is
\begin{equation}\label{past-cost}
 \Delta_d^{\leftarrow}(X)=
 \min_{\deg f\le d}\sum_{i\in S}
 \left(\frac{1+T(i)-a_i(X/L)f(t_i)}{1+Pa_i}\right)^2 .
\end{equation}
An empty row has no summand to share in either direction. It still contributes
one unit to the total energy, so the two minima for total energy have the same
additive term $h$.

For the block count, $Pa_i$ had a second interpretation as the number of pair
comparisons available in the block. Some of the new comparisons involve pairs
outside the block. We retain $Pa_i$ as a common scale so that a change in the
denominator cannot account for a change in the degree.

\begin{proposition}[One-sided and block comparisons]\label{thm:past}
For every represented row $i\in J$, uniformly as $X\to\infty$,
\begin{equation}\label{past-profile}
 \frac{L}{X}\frac{T(i)}{a_i}=2t_i+O(L^{-1}).
\end{equation}
In \eqref{past-cost} the line $f(t)=2t$ achieves excess $O(1/X)$. The best
constant $f(t)=c_X$ satisfies
\begin{equation}\label{past-constant}
 c_X\longrightarrow3,\qquad
 X\Delta_0^{\leftarrow}(X)\sim\frac{L^2}{27}.
\end{equation}
Consequently, for every sequence of nonnegative integer degrees $d=d(X)$,
\begin{equation}\label{past-threshold}
 \begin{aligned}
 \Delta_d^{\leftarrow}(X)=O(1/X)
   &\quad\Longleftrightarrow\quad d(X)\ge1\ \text{eventually},\\
 \Delta_d(X)=O(1/X)
   &\quad\Longleftrightarrow\quad d(X)\ge\log_\rho L-O(1).
 \end{aligned}
\end{equation}
\end{proposition}

\begin{proof}
\emph{Why the positions of the two summands cancel.}
Take one pair $p+q=2i$, $p<q$. To find an earlier use of $p$ we have to replace
$q$ by a smaller odd prime $q'$. Every such replacement works, since
$j=(p+q')/2$ is an integer between $3$ and $i-1$. There are $\pi(q)-2$ choices,
where $\pi(y)$ counts primes up to $y$. We have removed $2$ and $q$ itself.
Interchanging the summands gives $\pi(p)-2$ more incidences. Even when the
same earlier row occurs twice, the two shared summands are meant to be counted
separately. This proves Bilokon's identity~\cite[Theorem~2.2, (10)]{bilokon}
and gives its paired form on our retained rows,
\begin{equation}\label{past-pairs}
 T(i)=\sum_{p\in P_i}\bigl(\pi(2i-p-1)-1\bigr)
     =\sum_{\substack{p+q=2i,\ p<q\\p,q\in\PP}}
             \bigl(\pi(p)+\pi(q)-4\bigr).
\end{equation}
No pair on such a row has equal summands.

We need the same error bound for a small summand and for a summand comparable
to $X$. Uniformly for $2\le y\le4X$,
\[
 \pi(y)=y/L+O(X/L^2).
\]
For $y\le\sqrt X$ the trivial bound suffices. Above $\sqrt X$ use
$\pi(y)=y/\log y+O(y/\log^2 y)$~\cite[Sec.~27.12]{dlmf}. The cost of
replacing $1/\log y$ by $1/L$ is at most $2X u|\log u|/L^2$ after multiplication
by $y$, where $u=y/X$. The function $u|\log u|$ is bounded on $(0,4]$.
Each pair therefore contributes
\[
 \frac pL+\frac qL+O(X/L^2)=\frac{2i}{L}+O(X/L^2).
\]
Averaging over the $a_i$ pairs proves \eqref{past-profile}, even if $a_i=1$.
This step requires no information about how the pairs are distributed within a row.

\emph{Why a straight line suffices.}
Adding the unit in the numerator costs at most $L/X$ in the scaled gain. Put
$r_i^{\leftarrow}=L(1+T(i))/(Xa_i)=2t_i+O(1/L)$. Factoring the square
as in \eqref{reduce} gives, with $\omega_i=Pa_i/(1+Pa_i)$,
\begin{equation}\label{past-scaled}
 X\Delta_d^{\leftarrow}(X)=\frac{X^4}{L^2P^2}
 \min_{\deg f\le d}\frac1X\sum_{i\in S}
       \omega_i^2\bigl(r_i^{\leftarrow}-f(t_i)\bigr)^2 .
\end{equation}
Theorem~\ref{analytic} gives $P\sim3X^2/L^2$, so the prefactor is asymptotic
to $L^2/9$. For $f(t)=2t$ the mean square is $O(L^{-2})$. In the original
units this choice is simply $k_i=2i/L$.

\emph{Why a constant fails.}
Completing the square gives the unique minimizing constant for all sufficiently large $X$,
\[
 c_X=\frac{\sum_{i\in S}\omega_i^2 r_i^{\leftarrow}}
            {\sum_{i\in S}\omega_i^2}.
\]
We have $\omega_i=1+O(1/P)$ uniformly on $S$. The prime number theorem
bounds the number of discarded prime midpoints by $O(X/L)$, and
\eqref{good} bounds the number of empty rows by the same order. Omitting
these points from a bounded Riemann sum with mesh $1/X$ changes it by $o(1)$.
Thus $c_X\to\int_1^2 2t\dd t=3$ and
\[
 \frac1X\sum_{i\in S}\omega_i^2(r_i^{\leftarrow}-c_X)^2
 \longrightarrow \int_1^2(2t-3)^2\dd t=\frac13 .
\]
The product of $1/9$ and $1/3$ gives the constant in \eqref{past-constant}.
Every degree at least one permits the same line. If $d(X)=0$ infinitely
often, the scaled excess diverges along that subsequence. This proves the
first equivalence in \eqref{past-threshold}. The second is \eqref{target}.
\end{proof}

\pagebreak[4]
\paragraph{Where does the extra degree come from?}
For earlier rows the leading contributions of $p$ and $q$ add to $2i/L$
whatever their split. In a fixed block the possible partners of $p$ must lie
between $2X-p$ and $4X-p$. Once $p$ passes $2X$, the lower end becomes
negative and the available length starts to shrink. In units of $X$ that
length is $\ell(u)=2-\max(u-2,0)$ for $u=p/X\in[0,4]$. The sum of the two
lengths now depends on how far apart the two primes are. The leading average
derived in Section~\ref{sec:profile} is
\[
 \frac{2}{2t}\int_0^{2t}\ell(u)\dd u
   =4-\frac{2(t-1)^2}{t}=8-2t-\frac2t .
\]
\begin{center}
\begin{minipage}{\linewidth}
\centering
\setlength{\unitlength}{1pt}
\begin{picture}(430,147)
\small\sffamily
\color{blue}
\put(104,141){\makebox(0,0){\bfseries All earlier rows}}
\put(326,141){\makebox(0,0){\bfseries Fixed block}}
\newcommand{\partneraxes}{%
  \linethickness{0.35pt}\color{linecol}%
  \multiput(0,22)(0,22){4}{\line(1,0){150}}%
  \multiput(50,0)(50,0){3}{\line(0,1){88}}%
  \color{blue}\linethickness{0.5pt}%
  \put(0,0){\vector(1,0){166}}\put(0,0){\vector(0,1){102}}%
  \put(0,-10){\makebox(0,0){$0$}}\put(50,-10){\makebox(0,0){$1$}}%
  \put(100,-10){\makebox(0,0){$2$}}\put(150,-10){\makebox(0,0){$3$}}%
  \put(171,-9){\makebox(0,0){$u$}}%
  \put(-9,22){\makebox(0,0){$1$}}\put(-9,44){\makebox(0,0){$2$}}%
  \put(-9,66){\makebox(0,0){$3$}}\put(-9,88){\makebox(0,0){$4$}}%
}
\put(27,24){\partneraxes}
\put(249,24){\partneraxes}
\color{warm!13!white}
\polygon*(249,90)(249,112)(299,112)
\polygon*(349,112)(399,112)(399,90)
\color{sea}\linethickness{1.3pt}
\Line(27,90)(177,24)
\Line(249,68)(349,68)\Line(349,68)(399,46)
\color{warm}\linethickness{1.1pt}
\multiput(27,24)(10,4.4){15}{\Line(0,0)(6.4,2.816)}
\multiput(249,46)(10,4.4){5}{\Line(0,0)(6.4,2.816)}
\multiput(299,68)(10,0){10}{\line(1,0){6.4}}
\color{blue}\linethickness{1.7pt}
\Line(27,90)(177,90)
\Line(249,90)(299,112)\Line(299,112)(349,112)\Line(349,112)(399,90)
\put(102,99){\makebox(0,0){\footnotesize sum $=3$}}
\put(324,100){\makebox(0,0){\footnotesize sum $=4$}}
\put(55,51){\makebox(0,0){\color{warm}$u$}}
\put(72,81){\makebox(0,0){\color{sea}$3-u$}}
\put(278,77){\makebox(0,0){\color{sea}$\ell(u)$}}
\put(378,77){\makebox(0,0){\color{warm}$\ell(3-u)$}}
\end{picture}
\captionsetup{hypcap=false}

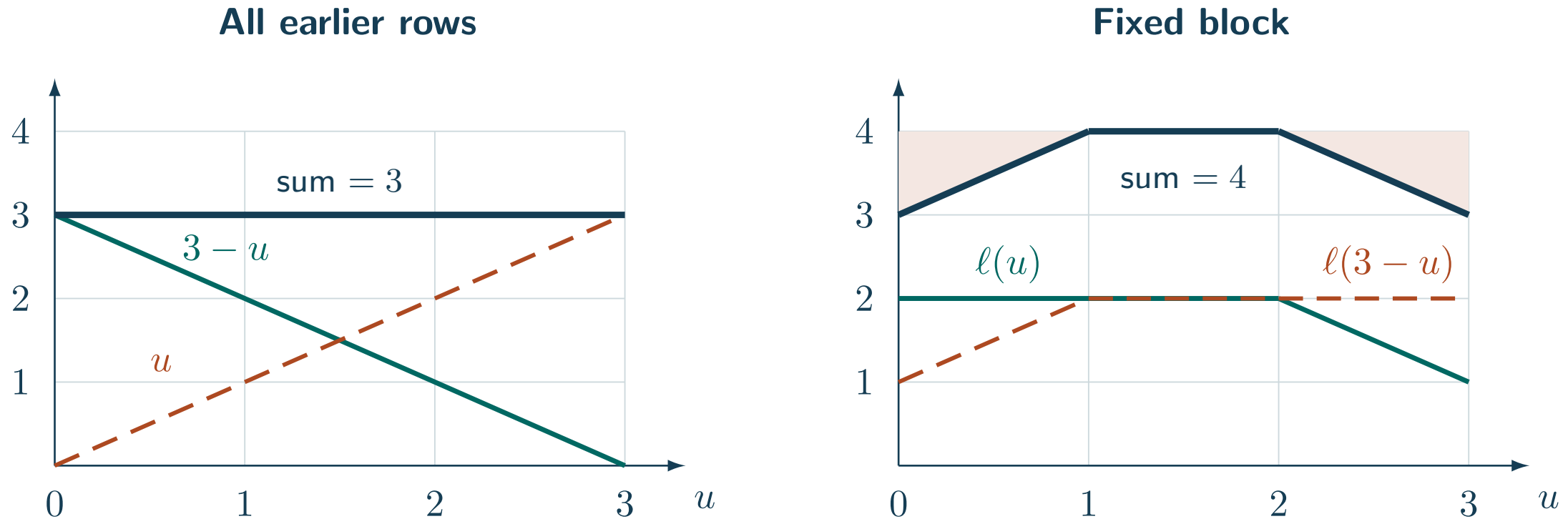
\captionof{figure}{Available partner lengths for a pair with $p+q=3X$.
The horizontal coordinate is $u=p/X$, so $q/X=3-u$. The solid green and
dashed orange lines give the two lengths in units of $X$. Their sum is the
dark upper line. The shaded triangles show the loss at the ends of the block.}
\label{partner-figure}
\end{minipage}
\end{center}

Figure~\ref{partner-figure} fixes $t=3/2$. Move one summand to the right by
one unit and the other moves to the left by the same amount. On the left the
gain in available length exactly offsets the loss. On the right each length is
capped at two. For $1\le u\le2$ both reach the cap. Outside that interval one
length shrinks while the other can grow no further. The two missing triangles
have total area one, so the mean height of the upper line is $4-1/3=11/3$,
exactly $g(3/2)$.

For general $t$ the area lost at the end of the interval is again triangular. Dividing this area by
the length of the averaging interval introduces the reciprocal term. That term
is why the block needs successively higher degrees as the tolerance tightens.
The one-sided count can draw on a longer list of rows and still need only a
straight line. Counting the comparisons alone would miss this distinction.

\subsection{Which comparison gives the smaller error?}\label{sec:reversal}

Suppose the controller can store only one number. It must apply the same gain
to every represented row. Which of the two ways of counting shared primes
would we prefer? Now give the controller one more number, so that the gain
can vary linearly with position. The answer changes.

\paragraph{The reversal in the three rows of Table~\ref{opening}.}
For $X=5$ the ideal gains in rows $6,8,9$ are $(4,5/2,3)$ for the block
and $(4,9/2,11/2)$ for the earlier rows. To see the effect of this change,
write $y=(y_6,y_8,y_9)$ for either triple. The quantity to minimize is
\[
 \frac{(y_6-k_6)^2}{36}
 +\frac{4(y_8-k_8)^2}{121}
 +\frac{4(y_9-k_9)^2}{121}.
\]
The best constant is the weighted mean of the three entries of $y$.
For a line, let $u,v,w$ be $y_i-k_i$ for the three rows after multiplication by
$1/6,2/11,2/11$, respectively. As in Section~\ref{exact}, the restriction
$k_6-3k_8+2k_9=0$ gives
\[
 12u-33v+22w=2(y_6-3y_8+2y_9).
\]
The right side is $5$ for the block and $3$ for the earlier rows. Squaring
it and dividing by $12^2+33^2+22^2=1717$ gives the minimum for a line.
\begin{center}
\begin{minipage}{\linewidth}
\centering
\captionsetup{hypcap=false}
\captionof{table}{Exact optima for $X=5$. The smaller excess in each column is in bold.}
\label{tab:reversal}
\begin{tabular}{@{}lccc@{}}
\toprule
Comparison & Best constant & Excess with that constant & Least excess with a line\\
\midrule
Fixed block & $1276/409$ & $\mathbf{1717/49489}$ & $25/1717$\\
All earlier rows & $1924/409$ & $1786/49489$ & $\mathbf{9/1717}$\\
\bottomrule
\end{tabular}
\end{minipage}
\end{center}
In Table~\ref{tab:reversal} the block gains are closer to a single value.
The other triple lies closer to a straight line. The
\href{https://luchesart.github.io/How-Complex-Must-a-Polynomial-Controller-Be/\#/live/node/18}{Live Lean example}
checks this reversal at $X=5$. The same ordering holds for all sufficiently large blocks.

\begin{corollary}[Reversal of the loss ordering]\label{cor:reversal}
For each fixed $d\ge0$, the block minimum $\Delta_d(X)$ is positive for
all sufficiently large $X$. On this range put
$R_d(X)=\Delta_d^{\leftarrow}(X)/\Delta_d(X)$. Then
\begin{align}
 R_0(X)&\longrightarrow R_*=\frac{1}{3\eta_0^2},
 & 3.5553617&<R_*<3.5553618, \label{ratio-constant}\\
 R_d(X)&=O_d\bigl((\log X)^{-2}\bigr)\longrightarrow0
 & &\text{for each fixed }d\ge1. \label{ratio-positive}
\end{align}
In particular, for every fixed $d\ge1$, both strict inequalities
\begin{equation}\label{order-switch}
 \Delta_0(X)<\Delta_0^{\leftarrow}(X),\qquad
 \Delta_d^{\leftarrow}(X)<\Delta_d(X)
\end{equation}
hold for all sufficiently large $X$.

For the fixed block, a rational gain of type $(2,1)$ suffices for excess $O(1/X)$.
More precisely, the same numerator and denominator work for every block,
\begin{equation}\label{fixed-quotient}
 r(t)=\frac{-2t^2+8t-2}{t},\qquad
 k_i=\frac{X}{L}r(t_i),\qquad E_X(k)-h=O(1/X).
\end{equation}
\end{corollary}

\begin{proof}
Theorem~\ref{optimal} gives $X\Delta_d(X)/L^2\to\eta_d^2/9>0$ for every
fixed $d$. This proves eventual positivity. At degree zero, the corresponding
one-sided limit is $1/27$ by \eqref{past-constant}. Dividing these limits
gives $R_*$. To check the decimal bounds, use \eqref{raw} and
\[
 \eta_0^2=\frac{106}{3}-32\log 2-(5-2\log 2)^2,\qquad
 0<\log 2-\sum_{j=1}^{36}\frac{1}{j2^j}<\frac{1}{37\cdot 2^{36}}.
\]
For the last bound, expand $-\log(1-1/2)$, replace $1/j$ in the tail by $1/37$ and sum
the geometric series. Substitution of the resulting rational bounds gives
\eqref{ratio-constant}.

For $d\ge1$ the line from Proposition~\ref{thm:past} is admissible, so
$X\Delta_d^{\leftarrow}(X)=O(1)$. The block quantity
$X\Delta_d(X)$ grows like $(\eta_d^2/9)L^2$. This gives
\eqref{ratio-positive}. The two limits lie on opposite sides of one,
which proves \eqref{order-switch}.

Finally, the denominator of $r$ is positive throughout $[1,2]$. Division
gives $r(t)=8-2t-2/t=g(t)$ on this interval. At every retained row the
gain in \eqref{fixed-quotient} is therefore exactly the one in \eqref{fine}.
Corollary~\ref{rules} gives its excess bound.
\end{proof}

\paragraph{Why does one extra coefficient change the answer?}
The best constant measures the spread of the ideal gains about their mean.
The block profile falls from $4$ to $3$, while the one-sided profile rises
from $2$ to $4$. Their mean squared deviations are $\eta_0^2$ and $1/3$,
respectively. Allow a slope and the whole leading variation of $2t$
disappears from the error. For the block, every polynomial of fixed degree
leaves a positive approximation error for the reciprocal term. Allow
division by the row position and the controller can reproduce that term
exactly.

These comparisons concern the two separately optimized excess energies.
The starting total at the summing junction in Figure~\ref{control-diagram}
changes from $1+B_i$ to $1+T(i)$. Applying $2t$ to the block would leave the discrepancy
$g(t)-2t$, which already equals $2$ at $t=1$. The ratio in
\eqref{ratio-constant} also excludes the common contribution $h$.
Adding $h$ to both minima preserves the inequalities in \eqref{order-switch}
but can change their ratio. The rational degrees refer to the scheduling
variable $t$. They give a sufficient construction and make no claim of
minimality among rational laws.

\section{Verification and scope}\label{sec:verification}

\paragraph{What has been checked?}
All seventeen numbered results have been verified in Lean. In particular,
the main theorem starts from the actual prime pairs. This matters because a proof of the
polynomial approximation estimates alone would leave open whether the arithmetic data satisfy
the hypotheses of those estimates.

\paragraph{Code and interactive proofs.}
The \href{https://luchesart.github.io/How-Complex-Must-a-Polynomial-Controller-Be/}{interactive proof map}
links each result to its Lean statement and proof. Select a result to inspect
its dependencies, or open one of the
\href{https://luchesart.github.io/How-Complex-Must-a-Polynomial-Controller-Be/\#/live}{nine Live Lean examples}
to change an input and check a step in isolation. Some examples take an
estimate as a hypothesis. The full project in the
\href{https://github.com/luchesart/How-Complex-Must-a-Polynomial-Controller-Be/}{GitHub repository}
includes the theorem that supplies it. The rounded entries of Table~\ref{numbers}
and the quadrature comparisons are numerical illustrations. The proof of
the degree law uses neither.
\begin{center}
\small
\url{https://luchesart.github.io/How-Complex-Must-a-Polynomial-Controller-Be/}\\
\url{https://github.com/luchesart/How-Complex-Must-a-Polynomial-Controller-Be/}
\end{center}

\paragraph{Following a row through the code.}
The \href{https://luchesart.github.io/How-Complex-Must-a-Polynomial-Controller-Be/PrimeGain_Lean.zip}{\texttt{PrimeGain} source archive}
uses Lean 4.19.0 and
\href{https://github.com/leanprover-community/mathlib4/tree/c44e0c8ee63ca166450922a373c7409c5d26b00b}{Mathlib (revision \texttt{c44e0c8ee63c})}.
The code records each unordered pair by its smaller summand.
For $16$ it stores $3$ and $5$. It recovers $13$ and $11$ by subtraction when it counts connections.
The expression
\texttt{PrimeGain.delta 5 1} denotes $\Delta_1(5)$, with the block
length first. The proof of
\texttt{five\_degree\_one} checks the arithmetic of this block and the optimum $25/1717$.

The finite results establish the stability and matrix tests and the energy split in Proposition~\ref{stable}.
They also give the projection identity, uniqueness and interpolation under the stated conditions
(Proposition~\ref{fit}), the incidence and error bounds
(Lemma~\ref{budget}), and the weighted minimax construction
(Proposition~\ref{cheb}).

\paragraph{From prime counts to the degree threshold.}
The declaration \texttt{prime\_gain\_theorems} brings
together Lemma~\ref{binary}, Theorems~\ref{optimal} and~\ref{analytic}, and Corollaries~\ref{degrees}
and~\ref{rules}. To see how the arithmetic enters
this proof, it helps to distinguish three estimates by what they count.

\emph{The total number of pairs.}
The proof of \texttt{pairMassLaw} needs counts of primes in residue classes
with a fixed modulus. These are supplied by
\texttt{progressionPNT}. The intermediate count uses the von Mangoldt
function, which gives weight $\log p$ to a prime power $p^m$, $m\ge1$, and zero to other
positive integers. This choice connects the count to a Dirichlet series. For a class coprime to the
modulus, the proof combines Mathlib's boundary-value theorem for the restricted series with the
Wiener--Ikehara theorem and Chebyshev bound formalized by the PNT+ project~\cite{pntplus}. Removing
the higher prime powers and then the logarithmic weights recovers the ordinary prime count.

\emph{The main contribution to one row.}
On the major arcs the denominator of a rational approximation
can increase with the block size. The fixed-modulus result alone would give no uniform
control of the error. The declaration
\texttt{primeSiegelWalfisz} gives such control for all moduli
$q\le(\log y)^B$ at counting limit $y$, for every fixed $B$. It uses the estimate for primitive Dirichlet
characters in the OpenAI manuscript collection~\cite{openaisw}. These characters weight residue classes in
a way that lets us isolate an individual class by orthogonality. The proof passes to characters
modulo $q$, isolates the class and removes the prime powers of exponent at least two and the
logarithmic weights. The major arcs then give the Ramanujan factors and, by Fourier inversion,
the integral of the two prime densities in \eqref{local}.

\emph{The error away from the major arcs.}
For each integer $k\ge0$ the project proves that some $B$
gives
\[
 \left|\sum_{n\le y}\Lambda(n)e(n\alpha)\right|\le X/L^k
 \qquad(0\le y\le4X)
\]
for all sufficiently large $X$ when $|\alpha-c/q|<q^{-2}$, $(c,q)=1$ and $L^B<q\le4X/L^B$. Here $\Lambda$ is
the von Mangoldt function above. Vaughan's identity splits the sum into two kinds of terms. In
Type~I sums one variable can be summed as a geometric progression. In Type~II sums the proof
uses Cauchy--Schwarz and the spacing of rational multiples on ranges of the form $[Y,2Y)$. The
cutoff identity and two spacing lemmas adapt arguments from~\cite{openaisw}. Partial summation recovers the
unweighted prime sum. Bessel's inequality then bounds the number of large errors. In Lemma~\ref{binary}
the constant for any real $K>0$ works for both frequency pairs and every subinterval of $[0,4X]$,
with either choice at each end. The exceptional set can depend on the subinterval.

The arithmetic estimates supply the expansion \eqref{expand}. The project derives both constants in \eqref{law}
by the Legendre estimates of Lemma~\ref{tails} and transfers the approximation to the rows by Lemma~\ref{sample}.
The final statements are
\texttt{optimal\_polynomial\_loss} and
\texttt{polynomial\_degree\_thresholds}. In Lean the upper bound
beyond the critical degree follows by keeping a polynomial already available
at that degree. The rule $f_X$ in Corollary~\ref{rules} uses the stronger overlap estimate for every fixed
logarithmic power.

\paragraph{What the applications establish.}
The module \texttt{ArithmeticApplications} proves the two-term
overlap estimate and both the finite and eventual forms of the floor criterion. The modules
\texttt{GainPrecision} and \texttt{RobustControl} account for coefficient rounding and matrix perturbations,
separately and together. The module \texttt{Pump} proves minimax uniqueness and both trajectory
bounds under the stated assumptions on the tank.

\paragraph{Checking the two counts.}
The proof of Proposition~\ref{thm:past} starts with the sets of prime summands
in \texttt{blockOverlap\_intersections} and \texttt{pastOverlap\_identity}.
The latter proves the identity of Bilokon inside Lean. The uniform prime count
comes from the modulus-one case of the estimate above. The declarations
\texttt{past\_energy\_split} and \texttt{pastDelta\_isLeast} connect the
scaled minimum to the original energy. The proof of
\texttt{one\_sided\_constant\_limit} computes $1/27$, and
\texttt{past\_and\_block\_thresholds} proves both equivalences for the
same arbitrary degree schedule.

\paragraph{Checking the reversal.}
The \href{https://luchesart.github.io/How-Complex-Must-a-Polynomial-Controller-Be/\#/map/18}{proof map entry}
for Corollary~\ref{cor:reversal} links to \texttt{ReversalFive.lean}, which checks
the worked block. The proof of \texttt{constant\_loss\_ratio} divides the two
limits, and \texttt{reversal\_ratio\_bounds} encloses the result using rational
arithmetic. The declaration \texttt{positive\_loss\_ratio\_rate} gives the
decay in \eqref{ratio-positive}. The theorem \texttt{loss\_order\_reversal}
proves both strict inequalities on the same tail for each fixed $d\ge1$.
Finally, \texttt{fixed\_rational\_block\_rate} checks the two polynomial
degrees, the sign of the denominator, the identity with $g$ and the resulting
bound on the arithmetic sample.

\paragraph{What determines the complexity of this controller?}
To answer the opening question we must specify which relations the system
measures and which functions the controller can evaluate. The same prime
pairs lead to a straight line when we count earlier uses and to a curve with
a reciprocal term when we compare within a block. For the latter, achieving
excess $O(1/X)$ costs a doubly logarithmic number of polynomial coefficients.
A single fixed quotient of polynomials reaches the same accuracy. This
distinction concerns the description of the gain law. Computing the underlying
prime counts is a separate task.

We can now return to the question of a missing representation. Even if the controller attained
the ideal gain on every represented row, an empty row would still return its unit signal. Once
the represented rows contribute less than one unit in total, the integer part of the energy gives
exactly $h$. Deciding whether that integer eventually vanishes requires an estimate of the total
energy sensitive to the empty rows themselves.

\clearpage
\paragraph{AI assistance.}
OpenAI tools assisted with the derivation and checking of estimates, manuscript
preparation, Lean code and numerical experiments. The control-theoretic approach was an idea of the author, the implementation was developed with multiple iterations with the active participation of both the author and the various models. The author guided the process of polishing the research, the formalization, the proof map (original idea of the author from october 2026). The author included in the paper what he thinks is the most important from this particular way of representing the prime numbers as a system.

\end{document}